\documentclass[11pt]{article}
\usepackage[T1]{fontenc}
\usepackage[utf8]{inputenc}
\usepackage{lmodern,microtype}
\usepackage[a4paper,margin=28mm]{geometry}
\usepackage{amsmath,amssymb,amsthm,mathtools,mathrsfs}
\usepackage{booktabs,array,enumitem}
\usepackage{xcolor}
\usepackage[numbers,square]{natbib}
\usepackage[colorlinks=true,linkcolor=blue!50!black,citecolor=blue!50!black,urlcolor=blue!50!black]{hyperref}
\usepackage{tikz-cd}

\usepackage{fancyhdr}
\numberwithin{equation}{section}
\theoremstyle{plain}
\newtheorem{theorem}{Theorem}[section]
\newtheorem{proposition}[theorem]{Proposition}
\newtheorem{lemma}[theorem]{Lemma}
\newtheorem{setting}[theorem]{Setting}
\newtheorem{corollary}[theorem]{Corollary}

\theoremstyle{definition}
\newtheorem{definition}[theorem]{Definition}

\newtheorem{example}[theorem]{Example}
\newtheorem{remark}[theorem]{Remark}
\newcommand{\OO}{\mathcal O}
\newcommand{\PP}{\mathbb P}
\newcommand{\NN}{\mathbb Z_{\ge0}}
\newcommand{\ZZ}{\mathbb Z}
\newcommand{\CC}{\mathbb C}
\newcommand{\Pic}{\operatorname{Pic}}
\newcommand{\Nm}{\operatorname{Nm}}
\newcommand{\ord}{\operatorname{ord}}
\newcommand{\inv}{\operatorname{inv}}
\newcommand{\Rect}{\operatorname{Rect}}
\newcommand{\ee}{\vec e}
\providecommand{\Vec}[1]{\vec{#1}}
\newcommand{\ff}{\vec f}
\renewcommand{\aa}{\mathbf a}
\newcommand{\bb}{\mathbf b}
\newcommand{\cc}{\mathbf c}
\newcommand{\tailop}{\mathsf B}
\newcommand{\ind}{\mathbf 1}

\newcommand{\cZ}{\mathcal Z}

\title{Three approaches to pointed and ramified Hurwitz-Prym-Brill-Noether Theory}
\author{Andrei Bud}
\date{}
\begin{document}
\maketitle
\begin{abstract}
We study pointed Hurwitz-Prym-Brill-Noether loci, for both \'etale and ramified double covers. We prove Conjecture 1.4 of Jensen concerning the dimension of Prym-Brill-Noether loci with gonality, and we provide dimension estimates for his Conjecture 1.5, concerning loci with a prescribed splitting type. 
\end{abstract}

\section{Introduction}\label{sec:setup} 

Starting with the work of Beauville and Mumford, see \cite{MumfordPrym} and \cite{Beau77}, the study of Prym varieties became an important topic  in Algebraic Geometry. One motivation for this study is their simplicity: these are $(g-1)$-dimensional Abelian varieties, but many aspects of their geometry comes from their connection to curves. Starting with an \'etale double cover $f\colon \widetilde{C} \rightarrow C$, one can consider the space 
\[ P_f\coloneqq \{ L \in \Pic^{2g-2}(\widetilde{C}) \ \mid \ \Nm_f(L) \cong \omega_C \}. \] 
This consists of two components, $P_f^+$ and $P_f^-$, distinguished on whether $h^0(\widetilde{C},L)$ is even or odd, respectively. These components are both translations of a $(g-1)$-dimensional Abelian variety, and furthermore, can be equipped with a principal polarization. The locus in $P_f^{+}$ where $h^0(\widetilde{C},L)\geq 2$ determines a divisor, denoted $\Xi$ and in this way we obtain a Prym map from moduli spaces of \'etale double covers to Principally polarized Abelian varieties 
\[ \mathrm{Prym}_g\colon \mathcal{R}_g \rightarrow \mathcal{A}_{g-1} \]
sending $f\colon \widetilde{C} \rightarrow C$ to $[P_f^+, \Xi]$. 

One can consider the Schottky problem, and study the properties of the elements of $\mathcal{A}_{g-1}$ appearing in image of the Prym map, see \cite{Beauville-Schottky}. Similarly to the Jacobians, the elements in the image of $\mathrm{Prym}_g$ satisfy strong conditions on the singularities of its theta divisor, and these are understood by looking at the loci where the line bundles $L$ have more sections than expected, cf. \cite{CasalainaMartin}. This led to the study of the Prym-Brill-Noether loci 
\[ V^r(f) \coloneqq \{ L \in P_f \ \mid \ \Nm_f(L) = \omega_C, \ h^0(\widetilde{C}, l) \geq r + 1 \ \textrm{and} \ h^0(\widetilde{C}, l) \equiv r + 1 \pmod 2 \}. \]
When the double cover is general in moduli, such loci are well understood. The space $ V^r(f)$ has dimension $g-1-\frac{r(r+1)}{2}$, see \cite{Bertram} and \cite{Welters}, and are empty when this number is negative, see \cite{SchwarzPrym}. Furthermore, they are smooth away from $V^{r+2}(f)$ and they are irreducible when $g-1-\frac{r(r+1)}{2} > 0$, see \cite{DebarreLefschetz}. When $g-1-\frac{r(r+1)}{2} = 0$, the cardinality of $V^r(f)$ is computed via intersection theory, by realizing the loci $V^r(f)$ as Lagrangian degeneration loci, see \cite{DeConciniPragacz}.
  
In recent years, several new approaches to Prym-Brill-Noether loci were considered, motivated by similar results coming from the study of Brill-Noether loci.
\begin{itemize}
	\item On one hand, one can view pointed Prym-Brill-Noether loci as Lagrangian degeneration and extend the study of \cite{DeConciniPragacz} and \cite{Welters} to this case, see \cite{tarasca-pointed-prym}. In a completely similar fashion, one can define Prym-Brill-Noether loci when the double cover $f \colon \widetilde{C} \rightarrow C$ is ramified, see \cite{Bud2026RamifiedPrym}. Such loci appear naturally as degenerations of Prym-Brill-Noether loci, when they degenerate to the boundary divisor $\Delta_0^{\mathrm{ram}}$. 
	
	\item Furthermore, many results about the birational geometry of $\mathcal{M}_g$ were obtained by a modular study of Brill-Noether conditions. Many results about universal Prym-Brill-Noether loci were obtained in recent years, such as the irreducibility of the universal Prym-Brill-Noether locus when $g-1-\frac{r(r+1)}{2} = 0$, see \cite{BudPrymIrr}, the class of the Prym-Brill-Noether divisor when $g-1-\frac{r(r+1)}{2} = -1$, see \cite{BudPBN}, and low genera uniruledness of moduli spaces of Prym curves, see \cite{FarVerNikulin}.
	
	\item More recently, tropical methods have been used to study how the
	dimension of $V^r(f)$ depends on the gonality of the base curve $C$, cf.\cite[Problem 3.6(1)]{JensenPaynesurvey}.
	Let $\mathcal R_g[k]\subseteq\mathcal R_g$ denote the locus of \'etale
	double covers $f\colon\widetilde C\to C$ for which $C$ admits a
	degree $k$ map $h\colon C\to\mathbb P^1$. For $k\geq 3$, this locus
	is irreducible by a result of Biggers and
	Fried \cite[Theorem 2]{BF86}. Using folded chains of loops,
	Len and Ulirsch \cite[Theorem B]{LU21} bounded
	$\dim V^r(f)$ for a general cover in $\mathcal R_g[k]$ when $k$ is
	even or $k>2r-2$. Creech, Len, Ritter, and
	Wu \cite[Corollary B]{tropicalPBN-4authors} extended this bound to
	all $k$, and Jensen \cite[Theorem 1.3]{Jensen2026GeneralCovers}
	subsequently sharpened it, recovering the classical dimension
	$g-1-\binom{r+1}{2}$ when $k\geq r+1$.
\end{itemize}

The goal of this paper is to provide the first complex geometry approach to this subject, and study Prym-Brill-Noether loci with gonality from three different perspectives. 

\begin{enumerate}
	\item First, we can consider the relation between pointed Brill-Noether loci and Prym-Brill-Noether loci in \cite{BudPrymIrr}, \cite[]{BudPBN} and \cite{Bud2026RamifiedPrym} and extend it to the case of curves of gonality $k$. This allows us to apply results from pointed Hurwitz-Brill-Noether theory in order to reobtain an upper-bound for $\dim V^r(f)$ as in \cite{LU21} and \cite{tropicalPBN-4authors}. 
	\item Another approach is to consider a double cover $f\colon \widetilde{C} \rightarrow C$, ramified at two points $p, q \in C$, and to consider a degree $k$ map $h\colon C \rightarrow \PP^1$ totally ramified at $p$ and $q$. In particular, if we consider the composition $h \circ f$, this map is totally ramified at points $P$ and $Q$ (i.e. the preimages of points $p$ and $q$, respectively). Having totally ramified points for the map $h \circ f$ allows us to use the methods of \cite{BudHaburcak2026PointedHurwitz} in order to study ramified Hurwitz-Prym-Brill-Noether loci and obtain dimension estimates.  
	
	\item Lastly, ramified Hurwitz-Prym-Brill-Noether loci appear naturally as degenerations of Prym-Brill-Noether loci with gonality as studied by Jensen in \cite{Jensen2026GeneralCovers}. This allows us to prove \cite[Conjecture 1.4]{Jensen2026GeneralCovers} and obtain bounds for \cite[Conjecture 1.5]{Jensen2026GeneralCovers}.
\end{enumerate}

\subsection{Degeneration to pointed Hurwitz-Brill-Noether theory}
\label{subsec:results}

We first bound $\dim V^r(f)$ by the dimension of a pointed
Brill-Noether locus on a curve of genus $g-1$. We choose the
marked point to be a point of total ramification of a degree
$k$ map to $\PP^1$. This gives an algebro-geometric proof of
the bound of Len and Ulirsch \cite[Theorem B]{LU21}, extended
to all $k$ by Creech, Len, Ritter and Wu
\cite[Corollary B]{tropicalPBN-4authors}.

\begin{theorem}\label{thm:firstbound}
	Let $g\geq 2$, $k\geq 3$ and $r\geq 0$. For a general tower $\widetilde C\xrightarrow{f}C\xrightarrow{h}\PP^1$, where $f$ is a connected \'etale double cover, $g(C)=g$ and $h$
	is simply branched of degree $k$, we have
	\[
	\dim V^r(f)\leq g-1-
	\sum_{j=1}^r\min\left\{j,\left\lceil\frac{k}{2}\right\rceil\right\}.
	\]
	If the right-hand side is negative, then $V^r(f)=\varnothing$.
\end{theorem}

In Section 2 we use the degeneration to $\Delta_1$ considered in
\cite[proof of Theorem 2.3]{BudPrymIrr}. We attach an elliptic
curve $E$ to a curve $Y$ of genus $g-1$ at a point $x$ and take
the double cover which is trivial over $Y$ and connected over $E$.
The norm condition determines the restriction of a limiting
line bundle to one copy of $Y$ from its restriction to the other.
The two points of attachment on the elliptic double cover differ
by a point of order two. Consequently, twisting by twice the
difference of the two copies of $Y$ leaves the restriction to
the elliptic component unchanged. Comparing sections of these
twists, each limit of a line bundle in $V^r(f)$ is associated
a line bundle $L\in\Pic^{g+r-1}(Y)$ satisfying
\[
h^0(Y,L(-2ix))\geq r+1-i
\qquad \textrm{for all} \ 0\leq i\leq r.
\]
Thus Proposition \ref{prop:boundary} reduces the problem to bounding
the dimension of $W^r_{g+r-1,(0,2,\ldots,2r)}(Y,x)$. We then apply the dimension formula of Bud and Haburcak \cite[Theorem 2.5]{BudHaburcak2026PointedHurwitz} to each
complete sequence compatible with the above inequalities.
We also show that the pointed locus attains the bound of
Theorem \ref{thm:firstbound} whenever the right-hand side
is nonnegative.

\subsection{Vanishing at a totally ramified point of a ramified double cover}
\label{subsec:intro-ramified}

Let $C$ have genus $g\geq 1$ and let $f\colon\widetilde C\to C$
be a double cover branched at $p$ and $q$, with ramification
points $P$ and $Q$, respectively. We assume that $\OO_C(p-q)$
has exact order $k\geq 2$. Equivalently, $k$ is the least degree
of a map $h\colon C\to\PP^1$ totally ramified at both $p$ and $q$.

In Section \ref{sec:residuals} we determine the irreducible
components of the space $\mathcal P_{g,2}[k]$ of such covers with
ordered branch points. The component on which
$\OO_{\widetilde C}(P-Q)$ has exact order $2k$ will be denoted by
$\mathcal P_{g,2}[k]^{\mathrm{prim}}$. For even $k$ this is the
whole space. For odd $k$ there is one further component, on which
$\OO_{\widetilde C}(P-Q)$ has order $k$.

Our goal will be to study subloci of the irreducible $g$-dimensional space
$$
	P_f=\Nm_f^{-1}(\omega_C)\subseteq\Pic^{2g-2}(\widetilde C)
$$
where the line bundles $L\in P_f$ have prescribed vanishing orders at the point $P$. In order to uniformize our approach, we study twisted line bundles $L(nP)$ for
$n>2g+2k$ with prescribed vanishing orders. By the Riemann-Roch Theorem the vanishing sequence has exactly $n-1$ entries and
contains $0,\ldots,2k-1$. Since $2kP$ is a fiber of $h\circ f$,
multiplication by a function with pole divisor $2kP$ lowers any
vanishing order $a\geq 2k$ by $2k$. Thus the complete vanishing
sequence is of the form
$$
	\aa(\ee)=\bigcup_{j=0}^{2k-1}
	\{j+2k\ell\mid 0\leq\ell\leq e_j\},
	\qquad \ee\in\NN^{2k},\quad \sum_j e_j=n-2k-1,
$$
with the entries listed in increasing order. We call such a
sequence \emph{full $2k$-admissible} and set
$$
	U^{\ee}(f,P)=
	\{M(nP)\mid M\in P_f,\ a(M(nP),P)\geq\aa(\ee)\}.
$$
The inequality is understood term by term. Then the dimension of these ramified Prym-Brill-Noether loci can be estimated combinatorially via the Prym elementary shifts described in Section \ref{sec:specialization}. We obtain

\begin{theorem}\label{thm:intro-ramified}
	Let $g\geq 1$, $k\geq 2$ and $n>2g+2k$. For a general
	$f\in\mathcal P_{g,2}[k]^{\mathrm{prim}}$ and $\ee$ a length $2k$ vector with non-negative entries. We have
	\[
	\dim U^{\ee}(f,P)\leq g-\nu_k(\ee).
	\]
	Furthermore, for every $r\geq 0$, the locus
	$V^{r}(f)=\{M\in P_f\mid h^0(\widetilde C,M)\geq r+1\}$
	satisfies
	\[
	\dim V^{r}(f)\leq g-\sum_{j=1}^{r+1}\min\{j,k\}.
	\]
	In each case a negative upper bound implies emptiness.
\end{theorem}

For $r\leq k-1$ the second bound agrees with the formula
$g-\binom{r+2}{2}$ of \cite[Theorem 1.2]{Bud2026RamifiedPrym}
for a general double cover branched at two points. 

In fact, this result can be improved since we have a good description of the vectors that can appear as splitting types of line bundles respecting the norm condition. We refer the reader to Proposition \ref{prop:prym-symmetry} and Theorem \ref{thm:prym-dimension} for the precise statements. 

\subsection{Orthogonal splitting types and dimension of Prym-Brill-Noether loci}
\label{subsec:intro-etale}

 In Section 8 we specialize
the \'etale double cover to an irreducible nodal cover. Its
normalization is a double cover branched at two points, to which
we can adapt the combinatorial approach via Prym elementary shifts from the ramified case. For an irreducible component $V^r(f)$, we obtain the dimension result predicted by Jensen
\cite[Conjecture 1.4]{Jensen2026GeneralCovers}.

\begin{theorem}\label{thm:intro-etale}
	Let $g\geq 2$, $k\geq 3$ and $r\geq 0$. For a general
	$f\colon\widetilde C\to C$ in $\mathcal R_g[k]$ we have
	\[
	\dim V^r(f)\leq g-1-\sum_{j=1}^r\min\{j,k-1\}
	=
	\begin{cases}
		g-1-\binom{r+1}{2}, & r+1\leq k,\\[3pt]
		g-1-(k-1)(r+1)+\binom{k}{2}, & r+1>k.
	\end{cases}
	\]
	If the right-hand side is negative, then $V^r(f)=\varnothing$. Furthermore, if the right-hand side is non-negative, $V^r(f)$ has an irreducible component of exactly this dimension.
\end{theorem}
Remark that $V^r(f)$ is not always irreducible: \cite{Horing} proves that for $k=3$, the Prym-Brill-Noether locus $V^2(f)$ consists of two irreducible components of dimension $g-4$. 

For $1\leq r\leq k-1$, Jensen proved equality whenever the
right-hand side is nonnegative
\cite[Theorem 1.3]{Jensen2026GeneralCovers}. To refine this estimate, fix a degree $k$ map $h\colon C\to\PP^1$
and put $A=(h\circ f)^*\OO_{\PP^1}(1)$. Following
\cite[Section 1.3]{Jensen2026GeneralCovers}, we use the norm
condition on $L\in P_f$ to give the bundle
$F_L=(h\circ f)_*L\otimes\OO_{\PP^1}(1)$ an orthogonal structure.
Consequently, there exists a vector $\Vec{e} = (e_1,\ldots, e_k)$ satisfying $0\leq e_1\leq\cdots\leq e_k$ such that
\[
F_L\simeq F_{\ee}\coloneqq
\bigoplus_{i=1}^k
\bigl(\OO_{\PP^1}(e_i)\oplus\OO_{\PP^1}(-e_i)\bigr).
\]
We denote by $U^{\ee}(f,h) \subseteq P_f$ the locus of line bundles with this exact splitting
type. For $L\in U^{\ee}(f,h)$ the projection formula gives
\[
h^0(\widetilde C,L\otimes A^{-m})
=\sum_{i=1}^k\max\{e_i-m,0\}\qquad \textrm{for all} \ m\geq 0.
\]
In particular, $h^0(\widetilde C,L)=\sum_{i=1}^k e_i$, so the vector determines the component of $P_f$ containing $U^{\ee}(f,h)$.

In Section \ref{subsec:etale-lower-bound} we deform $F_{\ee}$
as an orthogonal bundle. Its space of first-order deformations
has dimension
\[
c(\ee)=h^1(\PP^1,\wedge^2 F_{\ee})
=\sum_{i>j}\bigl(
\max\{e_i+e_j-1,0\}+\max\{e_i-e_j-1,0\}\bigr).
\]
Using this description, as well as the combinatorics of Prym elementary shifts, we obtain an estimate for $U^{\ee}(f,h)$.
\begin{theorem} \label{thm:conjecture 1.5} Let $f\colon\widetilde{C}\rightarrow C$ be general in $\mathcal{R}_g[k]$ and assume that $U^{\ee}(f,h)$ is non-empty. Then we have the dimension estimates 
\[ g-1-c(\ee) \leq  \dim U^{\ee}(f,h)\leq
g-1-\sum_{i>j}\max\{e_i+e_j-1,0\}.\]
\end{theorem}

Notice that when $e_k-e_1\leq 1$ the left-hand side and right-hand side are equal. After proving non-emptiness, Theorem \ref{thm:conjecture 1.5} immediately implies Theorem \ref{thm:intro-etale}.

\subsection{Outline of the paper}
\begin{itemize}
	\item In Section 2, we degenerate the Prym curve to a curve $Y$ of genus $g-1$ with an elliptic tail. Denoting by $x$ the point of attachment, we bound $\dim V^r(f)$
	by the dimension of $W^r_{g+r-1,(0,2,\ldots,2r)}(Y,x)$, cf.\
	Proposition \ref{prop:boundary}. We then use the pointed Hurwitz-Brill-Noether
	theory of \cite{BudHaburcak2026PointedHurwitz} to prove Theorem \ref{thm:firstbound}.
	
\item In Section \ref{sec:residuals}, we study the moduli space
$\mathcal P_{g,2}[k]$ of double covers $f\colon\widetilde C\to C$
of curves of genus $g$, branched at two ordered points $p,q\in C$
such that $\OO_C(p-q)$ has exact order $k$. We show that this
space is irreducible for $k$ even and has two irreducible components
for $k$ odd. Denoting by $P$ and $Q$ the ramification points above
$p$ and $q$, respectively, we distinguish the two components in the
latter case according to whether $\OO_{\widetilde C}(P-Q)$ has
order $k$ or $2k$, cf.\ Lemmas \ref{lemma: irreducible k-even}
and \ref{lemma: irreducible k-odd}.
	
	\item In Section \ref{sec:hyperelliptic}, we provide the necessary limit linear series result in order to study the combinatorics of Prym-Brill-Noether loci. We study the vanishing sequences of a $g^r_d$ at the two ramification
	points of a double cover of an elliptic curve.
	
	\item In Section \ref{sec:specialization}, we degenerate the source
	of the ramified double cover to a curve with a tail of genus two.
	We introduce Prym elementary shifts to describe how the prescribed
	vanishing at $P$ on the tail constrains the vanishing at the node
	on the other component. This gives a recursive upper bound for the
	dimension of $U^{\ee}(f,P)$, cf.\ Corollary \ref{cor:recursion}.
	
	\item In Section \ref{sec:cost}, we estimate the minimum number
	$\nu_k(\ee)$ of Prym elementary shifts needed to pass from
	$\aa(\ee)$ to $(0,1,\ldots,r)$. In particular, if at least $s$
	entries of $\aa(\ee)$ are greater than or equal to $r+2$, we show
	that $\nu_k(\ee)\geq\sum_{j=1}^s\min\{j,k\}$, cf.\
	Corollary \ref{cor:sectioncost}.
	
	\item In Section \ref{sec:replacement-pointed}, we use the recursion
	of Section \ref{sec:specialization} to prove by induction on the genus
	that $\dim U^{\ee}(f,P)\leq g-\nu_k(\ee)$. Since $h^0(M)$ counts
	the vanishing orders of $M(nP)$ at $P$ that are at least $n$, the
	estimate of Section \ref{sec:cost} gives the unpointed bound of
	Theorem \ref{thm:intro-ramified}.
	
	\item In Section 8, we return to \'etale double covers and prove the
	two bounds of Theorem \ref{thm:conjecture 1.5} for $\dim U^{\ee}(f,h)$.
	\begin{enumerate}[label=(\arabic*)]
		\item We obtain the lower bound by deforming $F_{\ee}$ as an
		orthogonal bundle on $\PP^1$, cf.\ Proposition \ref{prop:lowerbound}.
		
		\item For the upper bound, we specialize the cover to
		$\Delta_0^{\mathrm{ram}}$ and study vanishing at a ramification
		point of the normalized cover, cf.\
		Theorem \ref{thm:etale-ramified-comparison} and
		Corollary \ref{cor:ramified-explicit-dimension}.
	\end{enumerate}
	The two bounds agree for balanced splitting types. To conclude the
	proof of Theorem \ref{thm:intro-etale}, we construct line bundles
	of balanced splitting type on a double cover of a rational nodal
	curve and deform them to a general cover, cf.
	Proposition \ref{prop:balanced-prym-nonemptiness}.
\end{itemize}
\noindent\textbf{Acknowledgments.}
The author is very grateful to Martin Ulirsch for introducing him
to the questions studied in this paper and for several helpful
discussions on the application of Hurwitz-Brill-Noether theory
in this setting. The author is also grateful to David Jensen for his optimistic
conjectures \cite[Conjectures 1.4 and 1.5]{Jensen2026GeneralCovers}. Knowing the expected dimension helped the author develop the arguments of this paper. The author is currently supported by ERC Starting Grant SpiCE, no.101164820.

\noindent\textbf{Use of artificial intelligence.}
The main ideas underlying this paper are the author's own and
already appear in his earlier works
\cite{BudPrymIrr,BudPBN,Bud2026RamifiedPrym} and in his joint work
with Haburcak \cite{BudHaburcak2026PointedHurwitz}.
All the combinatorial arguments in this paper were developed with
the assistance of Artificial Intelligence. The author also used
these tools to improve the exposition, search for relevant literature
and identify potential gaps in the proofs. The author takes full
responsibility for the mathematical content of this paper.
\section{The pointed Hurwitz-Brill-Noether computation} 

The goal of this section is to prove Theorem \ref{thm:firstbound}. For this, we degenerate the base curve to a curve $Y$ of genus $g-1$ with an elliptic tail attached at $x$ and use  the combinatorics of Hurwitz-Brill-Noether theory to estimate dimensions of Prym-Brill-Noether loci.

\begin{setting} \label{setting:elliptic_tail}
	Let $Y$ be a smooth curve of genus $g-1$, let $x\in Y$, and let
	$\widetilde E\to E$ be a connected \'etale double cover of a smooth elliptic
	curve. Write $x_1,x_2\in\widetilde E$ for the points over the attaching point
	$x\in E$. Consider
	$$
	\widetilde C_0=Y_1\cup_{x_1}\widetilde E\cup_{x_2}Y_2
	\xrightarrow{f_0} C_0=Y\cup_xE,
	$$
	where each $Y_i\to Y$ is an isomorphism. Both curves are of compact type,
	and $\mathcal O_{\widetilde E}(x_2-x_1)$ has exact order two.
\end{setting}

We will use the standard pointed Brill-Noether notation
$$
	W^r_{g+r-1,(0,2,\ldots,2r)}(Y,x)
	=\left\{L\in\Pic^{g+r-1}(Y) \ \mid \
	h^0\bigl(Y,L(-2ix)\bigr)\ge r+1-i\quad \forall \ 0\leq i\leq r\right\}.
$$

\begin{proposition}\label{prop:boundary}
	For a regular one-parameter smoothing of $f_0$ in Setting \ref{setting:elliptic_tail}, with generic
	fiber $f_\eta$, we have
	$$
		\dim V^r(C_\eta,f_\eta)
		\le \dim W^r_{g+r-1,(0,2,\ldots,2r)}(Y,x).
$$
	In particular, emptiness of the pointed locus implies emptiness of the
	generic Prym-Brill-Noether locus.
\end{proposition}

\begin{proof}
	Use the proper relative Picard
	torsor whose special multidegree on $(Y_1,\widetilde E,Y_2)$ is
	$(g-2,1,g-1)$. A generic bundle of canonical norm extends, after base change,
	to this torsor. Its norm specializes to $\omega_{C_0}$: the norm and the
	relative dualizing bundle agree generically and have the same multidegree
	on the special fiber.
	
	The special norm fiber is therefore identified with a disjoint union of two copies of
	$\Pic^{g-2}(Y)$, with restrictions
$$
		\left(M,\ \mathcal O_{\widetilde E}(x_j),\
		\omega_Y(x)\otimes M^{-1}\right),\qquad j=1,2,
$$
to the three components $Y_1, \widetilde{E}$ and $Y_2$.  Indeed, the two degree one norm preimages of $\mathcal O_E(x)$ are
$\mathcal O_{\widetilde E}(x_1)$ and $\mathcal O_{\widetilde E}(x_2)$.
 Let $L_0$ be a line bundle on $Y_1\cup_{x_1}\widetilde E\cup_{x_2}Y_2$ whose restriction to the three components is as above.
	The gluing exact sequence and the Riemann-Roch Theorem give
	\begin{equation*}
		h^0(\widetilde C_0,L_0)=
		\begin{cases}
			2h^0\bigl(Y,M(-x)\bigr)+1,&j=1,\\
			2h^0(Y,M),&j=2.
		\end{cases}
	\end{equation*}
	The even component specializes to the $j=2$ component. Indeed, for general $M\in\Pic^{g-2}(Y)$ its associated line bundle $L_0$ satisfies $	h^0(\widetilde C_0,L_0) = 0$, so the odd component cannot specialize to this component by semicontinuity of $h^0$. The odd component consequently specializes to the $j=1$ component.
	
    Twisting an extension by the vertical line
	bundle $\mathcal O(m(Y_2-Y_1))$, the line bundle on the central fiber becomes
	\[
	M(mx),\qquad
	\mathcal O_{\widetilde E}\bigl(x_j+m(x_2-x_1)\bigr),\qquad
	\omega_Y((1-m)x)\otimes M^{-1}.
	\]
	For $m\equiv r+1\pmod2$, the middle restriction is
	$\mathcal O_{\widetilde E}(x_2)$. Its unique section vanishes at $x_2$ and
	not at $x_1$. Matching sections at the nodes and using the Riemann-Roch Theorem gives
	\begin{align*}
		h^0\bigl(\widetilde C_0,L_0\otimes\mathcal O(m(Y_2-Y_1))\bigr)
		&=h^0\bigl(Y,M(mx)\bigr)
		+h^0\bigl(Y,\omega_Y\otimes M^{-1}(-mx)\bigr)\notag\\
		&=2h^0\bigl(Y,M(mx)\bigr)-m.
	\end{align*}
	Every such twist is trivial on the generic fiber. Hence, because of the upper-semicontinuity of $h^0$, a specialization
	of $V^r(C_\eta,f_\eta)$ satisfies
	\[
	2h^0\bigl(Y,M(mx)\bigr)-m\ge r+1
	\qquad \forall m\equiv r+1\pmod2 .
	\]
	Taking $m=r+1-2i$ and setting $L=M((r+1)x)$ gives precisely the defining conditions for $W^r_{g+r-1,(0,2,\ldots,2r)}(Y,x)$. Using twists and restriction, we obtain an isomorphism $P_{f_0}^\pm \cong \Pic^{g+r-1}(Y)$. By the argument above, the support
	on the special fiber of the closure of $V^r(C_\eta,f_\eta)$ lies in $W^r_{g+r-1,(0,2,\ldots,2r)}(Y,x)$.
	Properness and upper-semicontinuity of fiber dimension prove	$$
	\dim V^r(C_\eta,f_\eta)
	\le \dim W^r_{g+r-1,(0,2,\ldots,2r)}(Y,x).
	$$
\end{proof}

Pointed Brill-Noether loci with gonality are well-understood in the case when the map is totally ramified at the marking, see \cite{BudHaburcak2026PointedHurwitz}. However, the totally ramified map to $\mathbb{P}^1$ imposes strong conditions on the vanishing orders: they must be $k$-admissible (i.e. if $a \geq k$ is a vanishing order for $L$ then $a-k$ is also). When $k$ is even, the vanishing sequence $(0,2,\ldots, 2r)$ is $k$-admissible and pointed Hurwitz-Brill-Noether Theory computes $\dim W^r_{g+r-1,(0,2,\ldots,2r)}(Y,x)$ immediately, see \cite[Theorem 1]{BudHaburcak2026PointedHurwitz}.

Let $\mathcal{H}^{\mathrm{tot}}_{g-1,k}$ the Hurwitz space parametrizing degree $k$ maps $C\rightarrow \mathbb{P}^1$, with $C$ of genus $g-1$, and totally ramified at a point $p\in C$. Then we have  

\begin{lemma}\label{lem:staircase}
	For a general $[h_Y\colon Y\to\PP^1,x]\in\mathcal{H}^{\mathrm{tot}}_{g-1,k}$, the dimension of the locus
$W^r_{g+r-1,(0,2,\ldots,2r)}(Y,x)$ satisfies the inequality 
$$
\dim W^r_{g+r-1,(0,2,\ldots,2r)}(Y,x) \leq 	g-1-\sum_{j=1}^r\min\left\{j,\left\lceil\frac{k}{2}\right\rceil\right\}.
$$
Furthermore, when the number is negative, the locus is empty. 
\end{lemma}

\begin{proof}
	We use the displacement numbers from \cite[Remark 1.17]{BudHaburcak2026PointedHurwitz}, but we do not require the sequence to be $k$-admissible.
	First consider any increasing sequence
	\[
	0\le a_0<\cdots<a_r,\qquad a_i\ge2i,
	\]
   and place the numbers in an $N \times k$ table as in \cite{BudHaburcak2026PointedHurwitz}. We look at the southernmost numbers in each column and take their displacement numbers $a_i-i$. We claim that the sum of these displacement numbers is at least
$$
		\sum_{j=0}^{r}\min\left\{j,\left\lceil\frac{k}{2}\right\rceil\right\}.
$$

	We prove the claim by induction on $r$. The case $r=0$ is immediate.
	Put $m=\min\{r,\lceil k/2\rceil\}$, and let $s$ be the number of columns
	occupied by $a_1,\ldots,a_r$. If $s\ge m$, delete $a_0$ and replace the
	remaining sequence by
	\[
	a_1-2<\cdots<a_r-2.
	\]
	Its $i$-th entry is at least $2i-2$.
	The columns are cyclically relabeled, and each remaining displacement
	number decreases by exactly one. A column containing only $a_0$ contributes a
	nonnegative number. Using the induction hypothesis, the original sum of contributions is therefore at least
	\[
	\sum_{j=1}^{r-1}\min\left\{j,\left\lceil\frac{k}{2}\right\rceil\right\}+s,
	\]
	which proves the claim in this case, since $s \geq \min\left\{r,\left\lceil\frac{k}{2}\right\rceil\right\}$.
	
	Suppose $s<m$ and denote the columns by $c_1,\ldots,c_s$. In column $i$, let $p_i$ and $q_i$ be the first and last indices in $\{1,\ldots,r\}$ contained in that column, and let $n_i$ be the number of occupied squares.
	Their positions differ by multiples of $k$, hence
	\[
	a_{q_i}-q_i\geq a_{p_i}+k(n_i-1)-q_i\geq 2p_i+k(n_i-1)-q_i.
	\]
	Summing over the $s$ columns, the first indices $p_i$ have sum at least
	$s(s+1)/2$, the last indices $q_i$ have sum at most $sr-s(s-1)/2$, and the number of occupied squares is $r$. Thus the sum of southernmost displacements
	is at least
	\[
	\sum_{i=1}^s(2p_i+k(n_i-1)-q_i) \geq s(s+1)+k(r-s)-sr+\frac{s(s-1)}2
	=(k-s)r-ks+\frac{3s^2+s}{2}.
	\]
	Since $k\ge2m-1$ and $r\ge m>s$, this is at least
	$mr-m(m-1)/2$: Indeed, using $k \geq 2m-1$, we obtain
	\[(k-s)r-ks+\frac{3s^2+s}{2} \geq (2m-1-s)r-(2m-1)s +\frac{3s^2+s}{2}  \]
	and we immediately check
	\[
	(2m-1-s)r-(2m-1)s +\frac{3s^2+s}{2} = mr-\frac{m(m-1)}{2} + (m-1-s)\left(r-m+\frac{3(m-s)}2\right)
	\]
	and hence the left hand side is at least $mr-\frac{m(m-1)}{2}$. Finally, $$mr-m(m-1)/2 = \sum_{j=1}^{r}\min\left\{j,\left\lceil\frac{k}{2}\right\rceil\right\}.$$
	This finishes the induction.
	
	Now let $L$ be a generic line bundle in a component of  $W^r_{g+r-1,(0,2,\ldots,2r)}(Y,x)$ and choose $N$ large enough so
	that $L((N-2)kx)$ is non-special for every $L\in\Pic^{g+r-1}(Y)$. Then, there exists a vector $\Vec{e}$ such that the complete vanishing sequence of $L(Nkx)$ is
	\[
	a(\vec e)=(a_0<\cdots<a_{Nk+r}),\qquad
	\vec e\in\mathbb Z_{\ge0}^{k},\qquad
	|\vec e|=Nk+r+1-k.
	\]
	Here $\vec e$ denotes the ordered vector of Pointed-Hurwitz-Brill-Noether locus. The defining inequalities on $L$ say precisely that
	\[
	a_{Nk+i}\ge Nk+2i\qquad(0\le i\le r).
	\]
	Apply the claim to $a_{Nk}-Nk<\cdots<a_{Nk+r}-Nk$.
	The displacement of its $i$-th entry is
	\[
	(a_{Nk+i}-Nk)-i=a_{Nk+i}-(Nk+i),
	\]
	so it is unchanged. In each occupied column this number is at most the
	displacement of the southernmost coin in the full sequence $a(\vec e)$.
	By \cite[Remark 1.17]{BudHaburcak2026PointedHurwitz}, the sum of those full-sequence displacements
	is $u(\vec e)+\inv(\vec e)$. Consequently
$$		u(\vec e)+\inv(\vec e)\ge
		\sum_{j=1}^{r}\min\left\{j,\left\lceil\frac{k}{2}\right\rceil\right\}.
$$
	By \cite[Theorem 2.5]{BudHaburcak2026PointedHurwitz}, the pointed Hurwitz-Brill-Noether locus $W^{\Vec{e}}(h_Y,x)$ has dimension $g-1-u(\vec e)-\inv(\vec e)$ and is empty when this number is negative. This implies that any irreducible component $W^{\Vec{e}}(h_Y,x)$ of the translation $W^r_{g+r-1,(0,2,\ldots,2r)}(Y,x) \otimes \mathcal{O}_Y(Nkx)$ has dimension at most $g-1-\sum_{j=1}^r\min\left\{j,\left\lceil\frac{k}{2}\right\rceil\right\}$ and is empty when this dimension is negative.
\end{proof}

\begin{remark}
	In fact, there exists a component $Z$ of $W^r_{g+r-1,(0,2,\ldots,2r)}(Y,x)$ attaining the equality
	$$
	\dim Z  = g-1-\sum_{j=1}^r\min\left\{j,\left\lceil\frac{k}{2}\right\rceil\right\},
	$$
	whenever the right-hand-side is non-negative. 
\end{remark}

\begin{proof}
	To prove equality, we exhibit vectors as in the proof of Lemma \ref{lem:staircase} attaining the equality
	$$ u(\vec e)+\inv(\vec e)  =
	\sum_{j=1}^{r}\min\left\{j,\left\lceil\frac{k}{2}\right\rceil\right\}. $$
	If $k$ is even, take
	\[
	e_{2j}=N+\left\lfloor\frac{2(r-j)}{k}\right\rfloor,
	\qquad e_{2j+1}=N-1\qquad \ \textrm{for all} \ 0\leq j<\frac{k}{2}.
	\]
	The last $r+1$ entries of $a(\vec e)$ are $Nk+2i$, for $0\le i\le r$.
	If $k$ is odd, take
	\[
	e_0=N,\qquad e_{2j-1}=N-1,\qquad
	e_{2j}=N+\left\lfloor\frac{2(r-j)}{k-1}\right\rfloor
	\qquad(1\le j\le(k-1)/2).
	\]
	Its last $r+1$ entries are $Nk$ and
	$Nk+2i+\lfloor2(i-1)/(k-1)\rfloor$ for $1\le i\le r$.
	In both cases $|\vec e|=Nk+r+1-k$, and direct substitution in the
	formulas for $u$ and $\inv$ gives
	\[
	u(\vec e)+\inv(\vec e)
	=\sum_{j=1}^{r}\min\left\{j,\left\lceil\frac{k}{2}\right\rceil\right\}.
	\]
\end{proof}

\begin{proof}[Proof of Theorem \ref{thm:firstbound}]
	Choose $[h_Y:Y\to\PP^1,x]$ general in
	$\mathcal{H}^{\mathrm{tot}}_{g-1,k}$. Glue it to a degree-$k$ map
	$h_E:E\to\PP^1$ totally ramified at $x$, with all other branching simple.
	The resulting admissible cover of a two-component rational target
	smooths to a simply branched degree $k$ cover. 
	
	Proposition \ref{prop:boundary} and Lemma \ref{lem:staircase} give the
	bound for this smoothing. Fiber dimension is upper semicontinuous in
	the universal proper Prym-Brill-Noether locus. Finally, the space of
	simply branched degree $k$ towers with a connected \'etale double cover
	is irreducible for $k\ge3$, see \cite[Theorem 2]{BF86}.
\end{proof}

\section{Irreducible components of the Prym moduli spaces with gonality}\label{sec:residuals}

In order to study ramified Prym-Brill-Noether loci with gonality, we require an analogue of the irreducibility theorem of Biggers and Fried \cite[Theorem 2]{BF86} for double covers of $C$ branched at two points $p$ and $q$. In this setting, we fix the least degree $k$ of a map $C\to\PP^1$ totally ramified at both $p$ and $q$.

We consider the ramified Prym moduli spaces
\[
\mathcal{P}_{g,2}[k]
\coloneqq \bigl\{[C,\eta,p,q]
\mid \ [C,p,q] \in\mathcal{M}_{g,2}, \ \eta^{\otimes2}\simeq\OO_C(p+q) \ \textrm{and} \ \mathcal{O}_C(p-q)\text{ is exactly }k\text{-torsion}\bigr\},
\]
dominating the moduli space 
\[
\mathcal{M}_{g,2}[k]
\coloneqq \bigl\{[C,p,q]\in\mathcal{M}_{g,2}
\mid \mathcal{O}_C(p-q)\text{ is exactly }k\text{-torsion}\bigr\}.
\]

Our goal is to prove that $\mathcal{P}_{g,2}[k]$ is irreducible when $k$ is even, and has exactly two irreducible components when $k$ is odd. This will immediately imply the same for 
\[
\mathcal{R}_{g,2}[k]  = \mathcal{P}_{g,2}[k]/{S_2}
\coloneqq \bigl\{[C,\eta,p+q] \in\mathcal{R}_{g,2}
\mid \ \mathcal{O}_C(p-q)\text{ is exactly }k\text{-torsion}\bigr\}.
\]
We will start with the case when $k$ is even.

\begin{lemma} \label{lemma: irreducible k-even}
	When $k$ is even, the moduli space $\mathcal{P}_{g,2}[k]$ is irreducible.
\end{lemma}

\begin{proof}
	We will prove this result by induction on the genus. For $g=1$ and any element $[E,\eta,p,q]\in\mathcal{P}_{1,2}[k]$,
	we take $o\in E$ such that $\mathcal{O}_E(o)\cong\eta$, and consider
	$o$ as the origin. We have
	\[
	p+q\sim\eta^{\otimes 2}\sim 2o
	\quad\Longrightarrow\quad q=-p.
	\]
	It follows that
	\[
	\operatorname{ord}(\mathcal{O}_E(p-q))=\operatorname{ord}_E(2p)=k,
	\]
	and hence $\operatorname{ord}_E(p)=2k$.
	
	This gives an isomorphism
	\[
		\mathcal{P}_{1,2}[k]\longrightarrow Y_1[2k],
	\]
	sending $[E,\eta,p,q]$ to $(E,o,p)$. It is well known that the modular curve $Y_1[2k]$ is irreducible, see \cite[Section 1.5]{DiamondShurman2005}.
	
	Next, we assume that $\mathcal{P}_{h,2}[k]$ is irreducible for every $h < g$ and prove it for $g$. We consider the clutching map 
	\[ \mathcal{M}_{g-1,2}[k] \times \mathcal{M}_{1,2}[k] \rightarrow \overline{\mathcal{M}}_{g,2}[k] \]
	gluing the second marking of the first component with the first marking of the second one. We consider the compactification of $\mathcal{R}_{g,2}$ described in \cite{BudKodPrym, Casa}, and consider the closure $\overline{\mathcal{P}}_{g,2}[k]$ inside this compactification. The fiber of $\overline{\mathcal{P}}_{g,2}[k]$ above the image of this clutching is  $\mathcal{P}_{g-1,2}[k]\times\mathcal{P}_{1,2}[k]$. But $\mathcal{P}_{g-1,2}[k]\times\mathcal{P}_{1,2}[k]$
	is irreducible and maps with degree $2^{2g-2}\cdot 2^2=2^{2g}$ onto its image. 
	
	But we know from \cite[Appendix A]{Aggarwal2026TotallyRamified} that
	$\mathcal{M}_{g,2}[k]$ is irreducible and from
	\cite[Lemma 10.3]{LarsonLarsonVogt2025Global} that
	$\overline{\mathcal{M}}_{g,2}[k]$ is smooth along the image of
	the clutching morphism. Since the forgetful morphism is finite
	\'etale over this locus, distinct irreducible components of
	$\overline{\mathcal{P}}_{g,2}[k]$ cannot intersect above it. Thus, via the induction hypothesis, it follows that $\mathcal{P}_{g,2}[k]$ is irreducible for all $g\geq 1$, when $k$ is even.  
\end{proof}

\begin{lemma} \label{lemma: irreducible k-odd}
	When $k$ is odd, $\mathcal{P}_{g,2}[k]$ has two irreducible components, distinguished via
	\[
	\mathcal{P}_{g,2}[k]^{\mathrm{can}}
	\coloneqq \bigl\{[C,\mathcal{O}_C(\frac{k+1}{2}\cdot p - \frac{k-1}{2}\cdot q),p,q]
	\mid \ [C,p,q] \in\mathcal{M}_{g,2}[k] \bigr\}, \ \textrm{and} 
	\]
	\[
	\mathcal{P}_{g,2}[k]^{\mathrm{prim}}
	\coloneqq \bigl\{[C,\eta,p,q] \in\mathcal{P}_{g,2}[k] 
	\mid \ \eta \not\cong \mathcal{O}_C(\frac{k+1}{2}\cdot p - \frac{k-1}{2}\cdot q)  \bigr\}.  
	\]
\end{lemma}

\begin{proof} Notice that the conclusion is immediate for one of the two components. The component $\mathcal{P}_{g,2}[k]^{\mathrm{can}}$ is irreducible, since it maps isomorphically to $\mathcal{M}_{g,2}[k]$, for which irreducibility is known, see \cite[Appendix A]{Aggarwal2026TotallyRamified} and \cite[Theorem 1]{Wajnryb1996}. We proceed to prove that $\mathcal{P}_{g,2}[k]^{\mathrm{prim}}$ is irreducible. 
	
    For $k$ odd, we start again with the case $g=1$. Let $o$ be such that $\eta=\mathcal{O}_E(o)$ and use this point as the origin, so that $q=-p$. We then have
	\[
	k=\operatorname{ord}(\mathcal{O}_E(p-q))=\operatorname{ord}_E(2p)
	\quad\Longrightarrow\quad
	\operatorname{ord}_E(p)\in\{k,2k\}.
	\]
	
	If $\operatorname{ord}_E(p)=k$, then
	\[
	\bigl(\eta(-p)\bigr)^{\otimes k}\cong\mathcal{O}_E
	\quad\Longrightarrow\quad
	\eta\cong\mathcal{O}_E\!\left(
	\frac{k+1}{2}p-\frac{k-1}{2}q\right),
	\]
	and we obtain the irreducible component $\mathcal{P}_{1,2}[k]^{\mathrm{can}}$. 
	
	If $\operatorname{ord}_E(p)=2k$, we obtain, as in the previous proof, an isomorphism
	\[
	\mathcal{P}_{1,2}[k]^{\mathrm{prim}}\longrightarrow Y_1[2k]
	\]
	with target an irreducible modular curve, cf. \cite[Section 1.5]{DiamondShurman2005}. Consequently, $\mathcal{P}_{1,2}[k]$
	has exactly two irreducible components and these map with degrees $1$ and $3$ onto $\mathcal{M}_{1,2}[k]$.
	
	When the genus is $2$, we consider the moduli spaces 
	$$ \mathcal{B}_n \coloneqq \{(C,L) \ \mid \ g(C) = 2, \ L \in \textrm{Pic}^0(C) \ \textrm{and} \ \textrm{ord}(L) = n\},$$
	which we know are irreducible because of \cite{MiraBern}. Let $n \in \{k, 2k\}$ and consider an element $(C,L) \in \mathcal{B}_n$. To see that $\mathcal{P}_{2,2}[k]^{\mathrm{prim}}$ is irreducible, we consider the Cartesian diagram  
	\[
	\begin{tikzcd}[column sep=large, row sep=large]
		\mathcal{P}_{2,2}[k]^{\mathrm{prim}}
		\arrow[r, "\gamma"]
		\arrow[d, "\pi"']
		\arrow[dr, phantom, "\ulcorner", very near start]
		& \mathcal{B}_{2k} \arrow[d, "\beta"] \\
		\mathcal{M}_{2,2}[k] \arrow[r, "\alpha"']
		& \mathcal{B}_k
	\end{tikzcd}
	\]
	where $\pi$ is the map forgetting the line bundle, $\gamma$ sends an element $[C,\eta, p,q]$ to $[C, \eta(-q)]$ and $\alpha, \beta$ are defined as
$$
		\alpha\colon \mathcal{M}_{2,2}[k]
		\longrightarrow \mathcal{B}_k, \qquad [C,p,q] \longmapsto [C,\mathcal{O}_C(p-q)]
$$
	and
$$
		\beta\colon \mathcal{B}_{2k}
		\longrightarrow \mathcal{B}_k, \qquad
		[C,L] \longmapsto [C,L^{\otimes 2}].
$$
All these maps are finite and their degrees are easily determined: 
\begin{itemize}
	\item The degree $\deg \pi  = 15$, since a non-trivial line bundle $\mathcal{O}_C(p+q)$ admits exactly $16$ distinct square roots, and only one of them is in $	\mathcal{P}_{2,2}[k]^{\mathrm{can}}$.
	\item The degree $\deg \alpha$ is either $1$ or $2$: if $[C,p,q]$ and $[C,p',q']$ share the same image, $p', q'$ are uniquely identified by the condition $h^0(C, p+q') = h^0(q+p') = 2$.  
	\item The degree $\deg \beta  = 15$: since $k$ is odd, among the $16$ square roots of a line bundle of exact order $k$, exactly one has order $k$ and the remaining $15$ have order $2k$.
\end{itemize}
   Assume that $Z$ is an irreducible component of $	\mathcal{P}_{2,2}[k]^{\mathrm{prim}}$. The commutative diagram gives the equality $\deg(\pi_{|Z})\cdot\deg(\alpha) = \deg{\gamma_{|Z}}\cdot \deg(\beta)$. Since $\deg(\beta) = 15$ and  $\deg(\alpha)  \in \{1,2\}$, we obtain that $\deg(\pi_{|Z})$ is a multiple of $15$. This implies $Z = \mathcal{P}_{2,2}[k]^{\mathrm{prim}}$. 
	
	In particular $\mathcal{P}_{2,2}[k] = \mathcal{P}_{2,2}[k]^{\mathrm{can}} \sqcup \mathcal{P}_{2,2}[k]^{\mathrm{prim}}$, mapping with degrees $1$ and respectively $15$ onto $\mathcal{M}_{2,2}[k]$. 
	
	 For the component $\mathcal{P}_{g,2}[k]^{\mathrm{prim}}$, notice that we have an isomorphism 
	\[ \mathcal{P}_{g,2}[k]^{\mathrm{prim}} \rightarrow \mathcal{M}_{g,2}[k]\times_{\mathcal{M}_g}\mathcal{R}_g, \]
	sending an element $[C, \eta, p,q]$ to $[C,\eta \otimes \mathcal{O}_C(\frac{k-1}{2}\cdot q -\frac{k+1}{2}\cdot p ), p,q]$. 
	
	We consider the clutching map 
	\[ \mathcal{M}_{1,2}[k] \times \mathcal{M}_{1,2}[k] \rightarrow \overline{\mathcal{M}}_{2,2}[k] \]
	glueing the second marking of the first component with the first marking of the second one. Then, the fiber of $\mathcal{M}_{2,2}[k]\times_{\mathcal{M}_2}\mathcal{R}_2$ over an element $[E_1\cup E_2, p, q]$ in the image is $J(E_1)[2] \times J(E_2)[2] \setminus \{({O}_{E_1}, \mathcal{O}_{E_2}) \}$. Monodromy acts transitively on this set (or equivalently, these elements smooth to sheets belonging to the same irreducible component).

	To finish the argument, we consider an element $[E_1\cup E_2 \cup \cdots \cup E_g, p,q]$ in the image off the clutching morphism 
	\[ \underbrace{\mathcal{M}_{1,2}[k] \times \mathcal{M}_{1,2}[k] \times \cdots \times \mathcal{M}_{1,2}[k]}_{g\textrm{ times}}  \rightarrow \overline{\mathcal{M}}_{g,2}[k]. \]
	The fiber of this element in $\overline{\mathcal{M}}_{g,2}[k]\times_{\overline{\mathcal{M}}_g}\overline{\mathcal{R}}_g$ is 
	\[ \prod_{i=1}^g J(E_i)[2] \setminus \{({O}_{E_1}, \mathcal{O}_{E_2},\ldots, \mathcal{O}_{E_g} ) \}.\] 
	Our last claim is that all these $2^{2g}-1$ elements are contained in the (closure of the) same irreducible component of $\overline{\mathcal{M}}_{g,2}[k]\times_{\overline{\mathcal{M}}_g}\overline{\mathcal{R}}_g$. This general claim is a simple consequence of the result for $g = 2$: Indeed, if 
	\[ (L_1, \ldots, L_g) \in \prod_{i=1}^g J(E_i)[2] \setminus \{({O}_{E_1}, \mathcal{O}_{E_2},\ldots, \mathcal{O}_{E_g} ) \}  \]
	and $L_i \not\cong \mathcal{O}_{E_i}$, then for any $(M_i, M_{i+1}) \in J(E_i)[2] \times J(E_{i+1})[2] \setminus \{({O}_{E_i}, \mathcal{O}_{E_{i+1}}) \}$, the elements $(L_1, \cdots, L_g)$ and $(L_1, \ldots, M_i, M_{i+1}, \ldots, L_g)$ are contained in the closure of the same irreducible components. This is a consequence of the case $g = 2$ and the clutching map 
	\[ \underbrace{\mathcal{M}_{1,2}[k] \times \mathcal{M}_{1,2}[k] \times \cdots \times \mathcal{M}_{1,2}[k]}_{g\textrm{ times}}  \rightarrow  \underbrace{\mathcal{M}_{1,2}[k] \times \cdots \times \mathcal{M}_{1,2}[k]}_{i-1\textrm{ times}} \times \overline{\mathcal{M}}_{2,2}[k] \times \underbrace{\mathcal{M}_{1,2}[k] \times \cdots \times \mathcal{M}_{1,2}[k]}_{g-i-1\textrm{ times}}. \]
	
	We consider the monodromy of the morphism $\overline{\mathcal{M}}_{g,2}[k]\times_{\overline{\mathcal{M}}_g}\overline{\mathcal{R}}_g \rightarrow \overline{\mathcal{M}}_{g,2}[k]$. A simple monodromy argument implies that all the $2^{2g}-1$ elements are contained in the closure of the same irreducible component of $\mathcal{M}_{g,2}[k]\times_{\mathcal{M}_g}\mathcal{R}_g$. This implies that $\mathcal{M}_{g,2}[k]\times_{\mathcal{M}_g}\mathcal{R}_g$ is irreducible, and hence so is $\mathcal{P}_{g,2}[k]^{\mathrm{prim}}$.
\end{proof}

\section{Linear series on hyperelliptic genus-two curves} \label{sec:hyperelliptic}

In this section we study the combinatorics of Brill-Noether and Prym-Brill-Noether conditions in genera one and two. We first derive inequalities relating the vanishing sequences of a linear series at two points of a genus two curve. We then study the additional restrictions imposed by the norm condition when these points are the ramification points of a double cover of an elliptic curve. The goal is to use upper-semicontinuity and inductive combinatorial arguments as in \cite{BudHaburcak2026PointedHurwitz} to obtain Theorem \ref{thm:intro-ramified}. 

\subsection{Vanishing of linear series on genus $2$ curves}
Let $\widetilde{E}$ be a smooth genus two curve and $P,Q\in \widetilde{E}$ distinct. Our goal is to understand the vanishing orders of limit linear series at two points simultaneously. 

%\begin{lemma}[Uniqueness of the degree-two pencil]\label{lem:g12}
%If a degree-two line bundle $L$ on $\widetilde{E}$ satisfies $h^0(\widetilde{E}, L)= 2$, then $L\simeq\omega_{\widetilde{E}}$. A line bundle of degree at most one has at most one section, and a degree three line bundle has exactly two sections.
%\end{lemma}
%\begin{proof}
%For degree two, Riemann-Roch gives $h^0(L)=1+h^0(\omega_{\widetilde{E}}\otimes L^{-1})$. The last bundle has degree zero, so a nonzero section makes it trivial. The other assertions follow from Riemann-Roch and the fact that a degree one pencil would give a degree one map to $\PP^1$.
%\end{proof}

\begin{lemma}\label{lem:twofiltrations}
Let $\ell=(L,V)$ be a $g_d^r$ on $\widetilde{E}$. Suppose that the vanishing conditions at $P$ and $Q$ satisfy $a(\ell,P)\ge\aa=(a_0<\cdots<a_r)$ and $a(\ell,Q)=\bb=(b_0<\cdots<b_r)$. Then, for every $0\le i\le j\le r$,
$$
h^0\bigl(\widetilde{E},L(-a_iP-b_{r-j}Q)\bigr)\ge j-i+1.
$$
Consequently, we obtain the inequalities
$$
a_i+b_{r-i}\leq d,\quad a_i+b_{r-i-1} \leq d-2 \quad \textrm{and} \ a_i+b_{r-j}\leq d-(j-i+2)\quad \textrm{when}\ j \geq i+2.
$$
Furthermore, the equality $a_i+b_{r-i-1} = d-2$ would force
$$L(-a_iP-b_{r-i-1}Q)\simeq\omega_{\widetilde{E}}.$$

\end{lemma}
\begin{proof}
The subspaces $V(-a_iP)$ and $V(-b_{r-j}Q)$ have dimensions at least $r+1-i$ and $j+1$. Their intersection therefore has dimension at least $j-i+1$. This proves 
$$
h^0\bigl(\widetilde{E},L(-a_iP-b_{r-j}Q)\bigr)\ge j-i+1.
$$
The subsequent inequalities are simple consequences of this result:
\begin{itemize}
	\item Using $h^0\bigl(\widetilde{E},L(-a_iP-b_{r-i}Q)\bigr)\geq 1$, we obtain $a_i+b_{r-i} \leq d$;
	\item The condition $h^0\bigl(\widetilde{E},L(-a_iP-b_{r-i-1}Q)\bigr)\geq 2$ implies $a_i+b_{r-i-1} \leq d-2$, and the equality will imply $L(-a_iP-b_{r-i-1}Q)\simeq\omega_{\widetilde{E}}$, since this is the only degree $2$ line bundle with two independent global sections; 
	\item When $j \geq i+2$ the inequality $h^0\bigl(\widetilde{E},L(-a_iP-b_{r-j}Q)\bigr)\ge j-i+1$ and the Riemann-Roch Theorem imply 
	\[ d-a_i-b_{r-j}= \deg L(-a_iP-b_{r-j}Q) \geq j-i+2. \]
\end{itemize}
This concludes all the cases for $i$ and $j$.
\end{proof}

\begin{lemma} \label{prop:noelliptic}
Suppose that $r\ge2$ and $a_0=0,a_1=1,a_2=2$. There is no $g_d^r$ on $\widetilde{E}$ satisfying both
\[
a(\ell,P)\ge\aa,
\qquad
 a(\ell,Q)\ge(d-1-a_r,\ldots,d-1-a_0).
\]
In particular, this pattern is impossible for any full $2k$-admissible profile.
\end{lemma}
\begin{proof}
We will assume such a $g^r_d$ exists and we will derive a contradiction. We apply the previous lemma for $i=0$, $j=1$ and obtain that $L(-(d-2)Q)\simeq\omega_{\widetilde{E}}$. Thus
\[
L\simeq\omega_{\widetilde{E}}((d-2)Q).
\]
Completely analogously for $i=1$ and $j=2$ we obtain
\[
L\simeq\omega_{\widetilde{E}}(P+(d-3)Q).
\]
The two expressions imply $P\sim Q$, which is impossible for distinct points on a positive genus curve.
\end{proof}

\subsection{Limit linear series on $\mathcal{R}_{1,2}[k]$}
\begin{setting} \label{setting:genus-1-and-2}
Let
\[
f:\widetilde{E}\longrightarrow E
\]
be a smooth double cover of an elliptic curve, branched at distinct points $p,q\in E$, with ramification points $P,Q\in \widetilde{E}$ lying over $p,q$, respectively. Denote the covering involution by $\iota$, and put
\[
P_f=\ker(\Nm_f:J(\widetilde{E})\to J(E)).
\]
\end{setting}

These double covers will serve as building blocks in our recursive estimates for the dimension of Prym-Brill-Noether loci. To carry out the recursion, we study the vanishing conditions that limit linear series can satisfy at the ramification points $P$ and $Q$. The key input is the exact torsion order of $P-Q$ for a general cover in the primitive locus of $\mathcal R_{1,2}[k]$, which we will next determine.

\subsubsection{Exact torsion order for ramified covers of an elliptic curve}\label{subsec:exacttorsion}
Recall the square root description of a ramified double cover \cite{Bud2026RamifiedPrym}: the cover is determined by a line bundle $\eta\in\Pic^1(E)$ satisfying
\[
\eta^{\otimes2}\simeq\OO_E(p+q) \qquad \textrm{and} \
f_{*}\OO_{\widetilde{E}}\simeq\OO_E\oplus\eta^{-1}.
\]
\begin{lemma}\label{lemma:exacttorsion}
Let $f:\widetilde{E}\longrightarrow E$ be a generic element of an irreducible component of $\mathcal{R}_{1,2}[k]$. Then, the pullback $f^*:J(E)\to J(\widetilde{E})$ is injective and satisfies
$$
\OO_{\widetilde{E}}(P-Q)\simeq f^*(\eta(-q)),\qquad
\eta^{\otimes2}(-2q)\simeq\OO_E(p-q).
$$
In particular, $\OO_{\widetilde{E}}(P-Q)$ is torsion of  
\begin{itemize}
	\item order $2k$ if $k$ is even; 
	\item order $2k$ if $k$ is odd and $f$ is generic in $\mathcal{R}_{1,2}[k]^{\mathrm{prim}}$; 
	\item order $k$ if $k$ is odd and $f$ is generic in $\mathcal{R}_{1,2}[k]^{\mathrm{can}}$.
\end{itemize}
\end{lemma}
\begin{proof}
The tautological section of $f^*\eta$ has zero divisor $P+Q$, cf. \cite[Proposition 4.1.6]{Laz04}, while $f^*q=2Q$ because $q$ is a branch point. Hence
\[
f^*\eta\simeq\OO_{\widetilde E}(P+Q),\qquad
f^*(\eta(-q))\simeq\OO_{\widetilde E}(P-Q).
\]
Together with $\eta^{\otimes2}\simeq\OO_E(p+q)$, this proves $\eta^{\otimes2}(-2q)\simeq\OO_E(p-q)$. To check injectivity, let $B\in J(E)$ satisfying $f^*B\simeq\OO_{\widetilde E}$. By the projection formula,
\[
1=h^0(\widetilde E,f^*B)
=h^0(E,B)+h^0(E,B\otimes\eta^{-1})
=h^0(E,B),
\]
since $\deg(B\otimes\eta^{-1})=-1$. Thus $B\simeq\OO_E$, proving that $f^*$ is injective.

We next compute the exact torsion order of $\mathcal{O}_{\widetilde{E}}(P-Q)$. By definition of $\mathcal R_{1,2}[k]$, the line bundle $\bigl(\eta(-q)\bigr)^{\otimes2}\simeq\OO_E(p-q)$ has exact order $k$, so $\bigl(\eta(-q)\bigr)^{\otimes2k}\simeq\OO_E$. Injectivity of $f^*$ gives
$$
N \coloneqq \ord\OO_{\widetilde E}(P-Q)=\ord\bigl(\eta(-q)\bigr), \quad \textrm{and} 
\quad \frac{N}{\gcd(N,2)}=k.
$$
If $k$ is even, this forces $N=2k$. Assume that $k$ is odd, and set
$$
\eta_0 \coloneqq \OO_E\!\left(\frac{k+1}{2}p-\frac{k-1}{2}q\right).
$$
By the definitions of the two components, $\eta\simeq\eta_0$ on $\mathcal R_{1,2}[k]^{\mathrm{can}}$, whereas $\eta\simeq\eta_0\otimes\epsilon$ for some nontrivial $\epsilon\in J(E)[2]$ on $\mathcal R_{1,2}[k]^{\mathrm{prim}}$. Since
\[
\eta_0(-q)=\OO_E\!\left(\frac{k+1}{2}(p-q)\right)
\]
has exact order $k$, the canonical component gives $N=k$. On the primitive component, oddness of $k$ gives
\[
\bigl(\eta(-q)\bigr)^{\otimes k}
\simeq\bigl(\eta_0(-q)\bigr)^{\otimes k}\otimes\epsilon^{\otimes k}
\simeq\epsilon\not\simeq\OO_E.
\]
Thus $N = 2k$, as required.
\end{proof}

\begin{remark}
     In addition to the previous result, the Riemann-Hurwitz Theorem gives
    \begin{equation}\label{eq:canonical}
    	\omega_{\widetilde{E}}\simeq\OO_{\widetilde{E}}(P+Q).
    \end{equation}
    In particular, $P,Q$ are conjugate to each other with respect to the hyperelliptic involution and neither is a Weierstrass point. They are ramification points of the elliptic double cover, not ramification points of the hyperelliptic pencil.
\end{remark}

\subsection{Conditions on linear series on $\mathcal{R}_{1,2}[k]^{\mathrm{prim}}$}
Consider the double cover of Setting \ref{setting:genus-1-and-2}, contained in the component $\mathcal{R}_{1,2}[k]^{\mathrm{prim}}$. Because we only want to study line bundles with canonical norm, we will next provide some vanishing order results concerning only such bundles and their translates.

For all integer $i$, define the locus of line bundles 
$$
Z_i=\{A\in P_f \ \mid \ h^0(\widetilde{E},A(iP+(1-i)Q))\geq 1\}.
$$
In order to describe these loci, let $q_i\in E$ be the unique point for which
\[
\OO_E(q_i)\simeq\OO_E(ip+(1-i)q).
\]

\begin{lemma}\label{lem:Z}
The map
\begin{equation}\label{eq:fibermap}
f^{-1}(q_i)\longrightarrow Z_i,
\qquad
z\longmapsto\OO_{\widetilde{E}}(z-iP+(i-1)Q)
\end{equation}
is a bijection of supports. Moreover, $Z_{i+2k}=Z_i=Z_{1-i}$, and
$$
Z_i\cap Z_j\ne\varnothing
\quad\Longleftrightarrow\quad
j\equiv i\text{ or }1-i\pmod{2k}.
$$
Furthermore, we have $Z_0=Z_1=\{\OO_{\widetilde{E}}\}$ and $Z_k=Z_{k+1}=\{\OO_{\widetilde{E}}(kP-kQ)\}$. Each of the other distinct loci consists of two points.
\end{lemma}
\begin{proof}
Let $A \in Z_i$ and consider the line bundle $A(iP+(1-i)Q)$. Every effective degree one line bundle is of the form $\OO_{\widetilde{E}}(z)$ for a unique $z$. In particular, we have the isomorphism $A(iP+(1-i)Q) \cong \OO_{\widetilde{E}}(z)$ and taking the norm restricts $z$ to a point in the preimage of $f^{-1}(q_i)$, as required. 

Periodicity modulo $2k$ is immediate, since $P-Q$ is exactly $2k$-torsion, see Lemma \ref{lemma:exacttorsion}. Next we want to prove that if $A\in Z_i$, then $A \in Z_{1-i}$. For this, we look at the degree $1$ line bundle $A(iP+(1-i)Q)$. Using the Riemann-Roch Theorem as well as $\iota^*A\simeq A^{-1}$ and $\omega_{\widetilde{E}} \cong \mathcal{O}_{\widetilde{E}}(P+Q)$, we obtain
\begin{align*}
h^0(\widetilde{E}, A(iP+(1-i)Q))
 &=h^0(\widetilde{E},\omega_{\widetilde{E}}\otimes A^{-1}(-iP +(i-1)Q))\\
 &=h^0\bigl(\widetilde{E},A^{-1}((1-i)P+iQ)\bigr)\\
 &=h^0\bigl(\widetilde{E}, A((1-i)P+iQ)\bigr).
\end{align*}
In the last equality we pull back by $\iota$, which fixes both $P$ and $Q$. This immediately implies $Z_i=Z_{1-i}$. 

For disjointness, let $A\in Z_i\cap Z_j$ and write
\[
\OO_{\widetilde{E}}(z)=A(iP+(1-i)Q),\quad
\OO_{\widetilde{E}}(z')=A(jP+(1-j)Q).
\]
Then $z-z'\sim(i-j)(P-Q)$. The right-hand-side is $\iota$-invariant, so applying $\iota$ and subtracting gives $z+\iota z'\sim\iota z+z'$.
\begin{itemize}
	\item If these effective degree-two divisors are distinct, they must be both canonical. Their line bundle is $\OO_{\widetilde{E}}((i+j)P+(2-i-j)Q)$, so $i+j\equiv1\pmod{2k}$.
	\item If the two divisor coincide, either $z=z'$, giving $i\equiv j\pmod{2k}$, or both $z,z'$ are fixed by $\iota$. Without loss of generality, we assume $z=P,z'=Q$. We then have
	\[
	A=\OO_{\widetilde{E}}((1-i)P+(i-1)Q)=\OO_{\widetilde{E}}(jQ-jP),\qquad \textrm{and hence} \ i-j\equiv1\pmod{2k}.
	\]
	Applying the norm condition for $\OO_{\widetilde{E}}(z')=A(jP+(1-j)Q)$ gives $k\mid j$. Hence $2k\mid2j$, and $i+j\equiv1\pmod{2k}$. Interchanging $P,Q$ yields the same conclusion.
\end{itemize}
 This proves 
\[ Z_i\cap Z_j\ne\varnothing
\quad\Longleftrightarrow\quad
j\equiv i\text{ or }1-i\pmod{2k}.\]

Finally, $q_i$ is a branch point only when $i\equiv0$ or $1\pmod k$, and we obtain $Z_0=Z_1=\{\OO_{\widetilde{E}}\}$ and $Z_k=Z_{k+1}=\{\OO_{\widetilde{E}}(kP-kQ)\}$. Otherwise the fiber has two distinct points.
\end{proof}

\subsection{Vanishing orders at the two points}

For convenience, choose representatives for the distinct loci:
$$
\cZ_0=Z_0,\quad \textrm{and} \quad
\cZ_h=Z_{h+1}\ (1\le h\le k-1).
$$

\begin{definition} \label{defi: correction vanishing}
For any integers $a$ and $n$, define the correction functions, with congruences modulo $2k$,
\begin{align*}
	\varepsilon_0(a,n)&=2\cdot \ind_{a\equiv n}+\ind_{a\equiv n-1},\\
	\varepsilon_h(a,n)&=\ind_{a\equiv n-h-1}+\ind_{a\equiv n+h}
	&& \ \textrm{for and} \ 1\leq h\leq k-2,\\
	\varepsilon_{k-1}(a,n)&=2\cdot \ind_{a\equiv n-k}+\ind_{a\equiv n-k-1}.
\end{align*}	
Furthermore, for line bundles $A \in P_f$, we set $\varepsilon_{A,n}=\varepsilon_h(\cdot,n)$ if $A\in \cZ_h$ for some $0\leq h \leq k-1$, and $\varepsilon_{A,n}=0$ otherwise.
\end{definition}

\begin{proposition}\label{prop:local}
Let $f\colon \widetilde{E}\rightarrow E$ be a double cover in $\mathcal{R}_{1,2}[k]^{\mathrm{prim}}$ with ramification points $P,Q \in \widetilde{E}$. Let $A\in P_f$ and let $\ell=(A(nP+(d-n)Q),V)$ be a $g_d^r$ with vanishing orders $a(\ell,P)\ge(a_0<\cdots<a_r)$ and $a(\ell,Q)=(b_0<\cdots<b_r)$. Then
$$
b_{r-i}\le d-2-a_i+\varepsilon_{A,n}(a_i) 
\qquad \textrm{for any} \ 0\leq i\leq r.
$$
\end{proposition}

\begin{proof}
Fix $0\le i\le r$ and put $L_A=A(nP+(d-n)Q)$. Applying Lemma \ref{lem:twofiltrations} with both indices equal to $i$ gives $h^0\bigl(\widetilde E,L_A(-a_iP-b_{r-i}Q)\bigr)
\ge1$. In particular, $d-a_i-b_{r-i}\ge0$, and we want to prove $d-a_i-b_{r-i}\ge2-\varepsilon_{A,n}(a_i)$.

If  $d-a_i-b_{r-i}= 0$, the line bundle $L_A(-a_iP-b_{r-i}Q)$ is trivial. Thus
\[
A\simeq\OO_{\widetilde E}((a_i-n)(P-Q)).
\]
Taking norms gives $\OO_E((a_i-n)(p-q))\simeq\OO_E$, hence $k\mid a_i-n$. Since $\OO_{\widetilde E}(P-Q)$ has exact order $2k$, the only possibilities modulo $2k$ are
\begin{enumerate}
	\item $$a_i-n\equiv0 \pmod {2k}, \quad \textrm{hence} \quad A\simeq\OO_{\widetilde E}, \quad \textrm{or}$$
	\item $$a_i-n\equiv k  \pmod {2k}, \quad \textrm{hence} \quad A\simeq\OO_{\widetilde E}(kP-kQ).$$
\end{enumerate}

In both cases, the definition of the correction functions gives $\varepsilon_{A,n}(a_i)=2$.

If $d-a_i-b_{r-i}=1$, the condition $h^0\bigl(\widetilde E,A((n-a_i)P+(1+a_i-n)Q)\bigr)\geq 1$ implies $A\in Z_{n-a_i}$. By Lemma \ref{lem:Z}, there is a unique $0\le h\le k-1$ such that $A\in\cZ_h$, and furthermore
\[
n-a_i\equiv h+1\ \text{or}\ -h\pmod{2k}.
\]
Equivalently, $a_i\equiv n-h-1$ or $n+h$. Thus Definition \ref{defi: correction vanishing} gives $\varepsilon_{A,n}(a_i)\ge1$ in every degree one case. Finally, if $d-a_i-b_{r-i}\ge2$, the claim follows from $\varepsilon_{A,n}(a_i)\ge0$. All cases therefore give
\[
d-a_i-b_{r-i} \geq 2-\varepsilon_{A,n}(a_i),
\]
which is the required inequality.
\end{proof}

\section{Prym elementary shifts and the dimension recursion}\label{sec:specialization}

We study how the pointed Prym-Brill-Noether loci degenerate when the source of the double cover acquires a genus-two tail. Our goal is to use upper-semicontinuity of fiber dimension to bound the dimensions of these loci by induction on the genus of the base curve. The combinatorial input for this induction comes from the Prym elementary shifts, which describe how the prescribed vanishing at the marked point on the tail constrains the vanishing at the node on the remaining component. This approach is analogous to the study of pointed Hurwitz-Brill-Noether loci in \cite[Section 2]{BudHaburcak2026PointedHurwitz}.

\begin{setting} \label{setting: cover} We consider an element in the boundary of $\mathcal{R}_{g,2}[k]$
\[
f_0:\widetilde{X}\cup_Q\widetilde{E}\longrightarrow X\cup_qE,
\]
where the restrictions $f_{0|\widetilde{X}}\colon \widetilde{X} \rightarrow X$ and $f_{0|\widetilde{E}}\colon \widetilde{E} \rightarrow E$ are generic elements of $\mathcal{R}_{g-1,2}[k]^{\mathrm{prim}}$ and $\mathcal{R}_{1,2}[k]^{\mathrm{prim}}$, respectively. The ramification points upstairs are $P\in \widetilde{E}$ and $R\in \widetilde{X}$; the node $Q$ is a ramification point of both components of the cover. For simplicity of notation, we denote $f_X \coloneqq f_{0|\widetilde{X}}$ and $f_E \coloneqq  f_{0|\widetilde{E}}$
\end{setting}
\begin{definition} \label{def:shift}
For $\ee\in\NN^{2k}$,  the elementary shifts
\begin{align*}
	t_j(\ee)&=
	\begin{cases}
		(e_0,\ldots,e_{j-2},e_j,e_{j-1},e_{j+1},\ldots,e_{2k-1}),&e_j>e_{j-1},\\
		\ee,&e_j\le e_{j-1},
	\end{cases}
	\quad \ \textrm{for} \ 1\leq j < 2k,\\
	t_0(\ee)&=
	\begin{cases}
		(e_{2k-1}+1,e_1,\ldots,e_{2k-2},e_0-1),&e_0>e_{2k-1}+1,\\
		\ee,&e_0\le e_{2k-1}+1.
	\end{cases}
\end{align*}
\end{definition}
\begin{example} \label{example:elementary} The following is an example of a shift for $k = 3$, with the elementary shift acting on column $2$, with numbering starting from $0$. 
	\[
	\begin{tikzpicture}[
		x=7mm, y=-7mm,
		cell/.style={draw=black!45, minimum size=7mm, inner sep=0pt},
		moved/.style={cell, draw=blue!60!black, fill=blue!10,
			text=blue!60!black, font=\boldmath}
		]
		\foreach \s/\c in {0/2,9/1} {
			\begin{scope}[shift={(\s,0)}]
				\foreach \a in {0,...,12,16}
				\node[cell] at ({mod(\a,6)},{int(\a/6)}) {$\a$};
				\foreach \j in {2,3} {
					\pgfmathtruncatemacro{\a}{6*\j+\c}
					\node[moved] at (\c,\j) {$\a$};
				}
			\end{scope}
		}
		\draw[->,thick] (6,1.5) -- node[above] {$t_2$} (8,1.5);
		\node at (2.5,4.2) {$\ee=(2,1,3,1,2,1)$};
		\node at (11.5,4.2) {$t_2(\ee)=(2,3,1,1,2,1)$};
	\end{tikzpicture}
	\]
\end{example}

These shifts were used in \cite{BudHaburcak2026PointedHurwitz} in order to understand the new vanishing orders of a pointed Hurwitz-Brill-Noether locus after degenerating to a curve with an elliptic tail. In our case, we need to understand the vanishing orders at the node, on the source curve with a genus $2$ tail. In this case, the vanishing orders at the node are not described by a simple elementary shift, but by a composition of them. This motivates the following definition. 

\begin{definition} \label{def:Prym-shift}
Let $n=2k+|\ee|+1$. We define the Prym elementary shifts to be
\begin{align*}
	\tailop_0(\ee)&:=(t_n\circ t_{n-1}\circ t_n)(\ee),\\
	\tailop_i(\ee)&:=(t_{n-i-1}\circ t_{n+i})(\ee),
	&&\ \textrm{for} \ 1\leq i\leq k-2,\\
	\tailop_{k-1}(\ee)&:=(t_{n-k}\circ t_{n-k-1}\circ t_{n-k})(\ee).
\end{align*}
\end{definition}

\begin{example} \label{example:Prym-elementary}
	Let $k=3$ and $\ee=(1,1,1,2,3,1)$. Since $n=16\equiv 4\pmod{6}$,
	we have $\tailop_0(\ee)=(t_4\circ t_3\circ t_4)(\ee)$.
	\[
	\begin{tikzpicture}[
		x=4.5mm, y=-4.5mm, font=\small,
		cell/.style={draw=black!45, minimum size=4.5mm, inner sep=0pt},
		moved/.style={cell, draw=blue!60!black, fill=blue!10,
			text=blue!60!black, font=\small\boldmath}
		]
		\foreach \s/\orders/\profile in {
			0/{15,16,22}/{1,1,1,2,3,1},
			9/{15,16,21}/{1,1,1,3,2,1},
			18/{14,16,20}/{1,1,3,1,2,1},
			27/{14,15,20}/{1,1,3,2,1,1}} {
			\begin{scope}[shift={(\s,0)}]
				\foreach \a in {0,...,11}
				\node[cell] at ({mod(\a,6)},{int(\a/6)}) {$\a$};
				\foreach \a in \orders
				\node[moved] at ({mod(\a,6)},{int(\a/6)}) {$\a$};
				\node at (2.5,4.4) {$(\profile)$};
			\end{scope}
		}
		\foreach \s/\i in {0/4,9/3,18/4}
		\draw[->,thick] (\s+6,1.5) --
		node[above] {$t_{\i}$} (\s+8,1.5);
	\end{tikzpicture}
	\]
\end{example}

Remark that the two elementary shifts in a block $\tailop_i$ for $1\le i\le k-2$ commute. Since vanishing orders are strictly increasing, a lower bound $a_i$ on the $i$-th vanishing order imposes a lower bound $a_i+j-i$ on the $j$-th vanishing order for every $j>i$. This observation motivates the following definition of rectification.

\begin{definition}
	For an integer list $ \mathbf{a} = (a_0,\ldots,a_r)$, its rectification is the least strictly increasing nonnegative list dominating it:
$$
		\Rect(\mathbf a)_0=\max\{a_0,0\},\qquad
		\Rect(\mathbf a)_j=\max(a_j,\Rect(\mathbf a)_{j-1}+1).
$$
\end{definition}

\begin{lemma}\label{lem:rectification} Let $\Vec{e}$ be a length $2k$ vectors with non-negative integer entries, and let $n = 2k + |\Vec{e}|+1$. For every full $2k$-admissible vanishing sequence $\aa(\ee)=(a_0<\cdots<a_r)$ and every $0\leq i \leq k-1$,
$$
\Rect\bigl((a_j-\varepsilon_i(a_j,n))_{j=0}^r\bigr)
=\aa(\tailop_i(\ee)).
$$
\end{lemma}
\begin{proof}
View the entries of $\aa(\ee)$ as occupied nonnegative integers as in Example \ref{example:elementary} and Example \ref{example:Prym-elementary}. For $1\leq i \leq k-2$, the Prym elementary shift acts on two disjoint pairs of columns. If $a_j$ is an entry of column $t$, for $t \neq n-i-1$ or $n+i$, then $a_j-\varepsilon_i(a_j,n) = a_j$. Otherwise, if $t$ is either $n-i-1$ or $n+i$, $a_j-\varepsilon_i(a_j,n) = a_j-1$, and the entry decreases by $1$ in $\Rect\bigl((a_j-\varepsilon_i(a_j,n))_{j=0}^r\bigr)$ if and only if $a_j-1$ was not already an entry of $\textbf{a}(\Vec{e})$. This is the same as the action of the Prym elementary shift $\tailop_i$. 

For $i=0$, we look at the entries of $\aa(\ee)$ appearing in the triples
\[
\{n-2+2k\ell,n-1+2k\ell,n+2k\ell\},\qquad\ell\in\ZZ.
\]
The subtraction of $\varepsilon_0$ sends all entries of $\aa(\ee)$ appearing in such a triple to the left endpoint $n-2+2k\ell$. Rectification packs them, in order, into the leftmost available positions of that triple. No occupant moves past its left endpoint. This packing is exactly the three move sorting operation $t_nt_{n-1}t_n$. The same argument works for $\varepsilon_{k-1}$ instead of  $\varepsilon_0$ and we obtain the conclusion.
\end{proof}

In order to obtain an upper-bound for the dimension of the pointed Hurwitz-Prym-Brill-Noether loci, we want to understand how such loci degenerate and use an induction argument on the induction. This approach is the Prym analogue of \cite[Proposition 2.1]{BudHaburcak2026PointedHurwitz}

\begin{proposition}\label{prop:specialization} Let $g\ge2$ and consider the boundary cover
	\[
	f_0:\widetilde{X}\cup_Q\widetilde E\longrightarrow X\cup_qE
	\]
	introduced in Setting \ref{setting: cover}. Fix $\ee\in\NN^{2k}$ satisfying $|\ee| > 2g-1$ and set $r=2k+|\ee|-1.$ Let $(L_{\widetilde{X}},V_{\widetilde{X}}),(L_{\widetilde{E}},V_{\widetilde{E}})$ be a crude limit $g_{2g+r}^r$ with the two aspects respecting the twisted norm conditions 
\[ \Nm_{f_X}L_{\widetilde{X}} \simeq\omega_X((r+4)q) \ \textrm{and} \
\Nm_{f_E}L_{\widetilde E} \simeq\OO_E((r+2)p+(2g-2)q).\]
 Suppose the vanishing orders satisfy $a((L_{\widetilde{E}},V_{\widetilde{E}}),P)\ge\aa(\ee)$.

Then the complete line bundle $L_{\widetilde{X}}^\flat \coloneqq L_{\widetilde{X}}(-2Q)$ has degree $(2g-2)+r$ and exactly $r+1$ sections, and satisfies
\begin{equation*}\label{eq:specialization-old}
\begin{cases}
a(L_{\widetilde{X}}^\flat,Q)\ge\aa(\ee),& \ \mathrm{if} \ L_{\widetilde E}\notin\bigcup_i\cZ_i \otimes \mathcal{O}_{\widetilde{E}}((r+2)P + (2g-2)Q), \ \mathrm{or}\\
a(L_{\widetilde{X}}^\flat,Q)\ge\aa(\tailop_i(\ee)),& \ \mathrm{if} \ L_{\widetilde E}\in\cZ_i\otimes \mathcal{O}_{\widetilde{E}}((r+2)P + (2g-2)Q) , \ \mathrm{for \ some} \ 0\le i\le k-1.
\end{cases}
\end{equation*}
\end{proposition}
\begin{proof}
We consider the degree $0$ line bundle $A \coloneqq L_{\widetilde E}(-(r+2)P-(2g-2)Q)$ and denote the vanishing orders at the node by $\bb \coloneqq a((L_{\widetilde{E}},V_{\widetilde{E}}),Q)$ and $\cc = a((L_{\widetilde{X}},V_{\widetilde{X}}),Q)$. 

We know from Proposition \ref{prop:local} and the definition of limit linear series that
\[
b_{r-j}\le 2g+r-2-a_j+\varepsilon_{A, r+2}(a_j),
\qquad c_j+b_{r-j}\ge 2g+r.
\]
This implies
\begin{equation*}
c_j\ge a_j+2-\varepsilon_{A, r+2}(a_j).
\end{equation*}
The Riemann-Roch Theorem, together with $\deg L_{\widetilde{X}}^\flat = 2g+r-2 > 4g-4 + 2k$ imply $h^0(L_{\widetilde{X}}^\flat)=r+1$. This implies the inequality 
\[ a(L_{\widetilde{X}}^\flat,Q)\geq \Rect(\mathbf a-\varepsilon_{A,r+2}(\textbf{a})).\]
But the right-hand-side is $\textbf{a}(\Vec{e})$ when $A\notin\bigcup_{i=0}^{k-1}\cZ_i$ and $\textbf{a}(\tailop_i(\Vec{e}))$ when $A \in \cZ_i$ for some $0\leq i \leq k-1$, see Lemma \ref{lem:rectification}. This concludes the proof.
\end{proof}

We adapt the description in \cite[Section 1.1]{Jensen2026GeneralCovers} to our ramified setting. Let $f:\widetilde C\to C$ be a smooth double cover as above, with $g(C)=g$, and let $P\in\widetilde C$ be one of the two ramification points, with $p=f(P)$. For $\ee\in\NN^{2k}$, put $r=2k+|\ee|-1$ and assume $|\Vec{e}| > 2g-1$. We define the closed pointed locus
$$
U^{\ee}(f,P) \coloneqq 
\left\{L\in\Pic^{2g+r}(\widetilde C)\;\middle|\;
\begin{aligned}
\Nm_f L&\simeq\omega_C((r+2)p)\\
a(L,P)&\ge\aa(\ee)
\end{aligned}
\right\}.
$$
Here $a(L,P)$ is the complete vanishing sequence: the degree assumption gives $h^0(\widetilde C,L)=r+1$, and the vanishing condition means $h^0(\widetilde C,L(-a_jP))\ge r+1-j$ for every $0\le j\le r$, where $\aa(\ee)=(a_0<\cdots<a_r)$.

Let $U_0^{\ee}(f_0,P)$ be the image, after forgetting the aspect subspaces, of the limit linear series in Proposition \ref{prop:specialization} under
\[
(L_{\widetilde X},L_{\widetilde E})\longmapsto
\bigl(L_{\widetilde X},\,
L_{\widetilde E}(-(r+2)P-(2g-2)Q)\bigr).
\]
Thus $U_0^{\ee}(f_0,P)\subseteq\Pic^{2g+r}(\widetilde X)\times\Pic^0(\widetilde E)$ and the proposition gives
$$U_0^{\ee}(f_0,P) = 
\bigl(U^{\ee}(f_X,Q)\otimes\OO_{\widetilde X}(2Q)\bigr)\times P_{f_E} \cup\bigcup_{i=0}^{k-1}
\bigl(U^{\tailop_i(\ee)}(f_X,Q)\otimes\OO_{\widetilde X}(2Q)\bigr)\times\cZ_i.
$$
We can use this to estimate the dimension of $U^{\ee}(f,P)$ for $f$ a generic element of $\mathcal{R}_{g,2}[k]^{\textrm{prim}}$. 

\begin{corollary}\label{cor:recursion}
In Setting \ref{setting: cover}, fix $\ee$ and $r$ as in Proposition \ref{prop:specialization}. Let $f$ be a generic element of $\mathcal{R}_{g,2}[k]^{\textrm{prim}}$. Then we have the inequality
$$
	\begin{aligned}
		\dim U^{\ee}(f,P)
		&\le\dim U_0^{\ee}(f_0,P)\\
		&\le\max\left\{
		1+\dim U^{\ee}(f_X,Q),\,
		\max_{0\le i\le k-1}\dim U^{\tailop_i(\ee)}(f_X,Q)
		\right\}.
	\end{aligned}
$$
Empty loci are assigned dimension $-\infty$.
\end{corollary}
\begin{proof}
Consider a one-parameter admissible cover smoothing of $(f_0,P,R)$ with all fibers in $\mathcal R_{g,2}[k]^{\mathrm{prim}}$, and denote its geometric generic fiber by $(f_\eta,P_\eta,R_\eta)$. We consider the scheme-theoretic closure of $U^{\ee}(f_\eta,P_\eta)$ in the proper relative Picard model with special multidegree $(2g-2+r,2)$ over the central fiber.

An element$(L_{\widetilde{X}}, L_{\widetilde{E}})$ in the closure of $U^{\ee}(f_\eta,P_\eta)$ over the central fiber satisfies the norm conditions
\[
\Nm_{f_X}L_{\widetilde{X}}\simeq\omega_X((r+2)q),\qquad
\Nm_{f_E}L_{\widetilde{E}}\simeq\OO_E((r+2)p-rq),
\]
as well as the vanishing order conditions imposed by $\textbf{a}(\Vec{e})$ at $P$. Using proposition \ref{prop:specialization}, the locus cut out by these conditions is exactly 
\[ U^{\ee}(f_X,Q)\times \bigl(P_{f_E}\otimes\OO_{\widetilde E}((r+2)P-rQ)\bigr) \cup\bigcup_{i=0}^{k-1}
U^{\tailop_i(\ee)}(f_X,Q)\times\bigl(\cZ_i\otimes\OO_{\widetilde E}((r+2)P-rQ)\bigr). \]
This space is just a twist of $U_0^{\ee}(f_0,P)$. Using upper-semi-continuity of fiber dimension, we obtain the conclusion: 
\begin{align*}
		\dim U^{\ee}(f,P)
		&\le\dim U_0^{\ee}(f_0,P)\\
		&\le\max\left\{
		1+\dim U^{\ee}(f_X,Q),\,
		\max_{0\le i\le k-1}\dim U^{\tailop_i(\ee)}(f_X,Q)
		\right\}.
\end{align*}
\end{proof}

\section{The combinatorics of Prym elementary shifts}\label{sec:cost}

In order to estimate the dimension of (pointed)-Hurwitz-Prym-Brill-Noether loci, we define the following invariants, in the convention of \cite{BudHaburcak2026PointedHurwitz}:
\begin{definition} Let $\ee \in \ZZ^{2k}$, then we define
	\begin{align*}
		u(\ee)&=\sum_{0\leq i, j \leq 2k-1}\max\{e_i-e_j-1,0\}, \ \textrm{and}\\
		\inv(\ee)&=\#\{(i,j):0\le i<j<2k,\ e_i<e_j\}.\nonumber
	\end{align*}
\end{definition}

These invariants are well-behaved with respect to the elementary shifts in Definition \ref{def:shift}: We know from \cite[Proposition 1.16]{BudHaburcak2026PointedHurwitz} that each nontrivial $t_j$ decreases $u+\inv$ by exactly one. Furthermore $u(\ee)+\inv(\ee)=0$ precisely for the unique initial vector $\ee_{\mathrm{in}}$ satisfying $\textbf{a}(\ee_{\mathrm{in}}) = (0,1,\ldots,r)$.

\begin{definition}\label{def:cost}
Define $\nu_k(\ee)$ to be the minimum number of nontrivial Prym elementary shifts (cf. Definition \ref{def:Prym-shift}) required to turn $\ee$ into $\ee_{\mathrm{in}}$. 

In this definition, a Prym elementary shift $\tailop_i$ is nontrivial for a vector $\ff$ if $\tailop_i(\ff) \neq \ff$. A nontrivial $\tailop_i$ counts once, regardless of how many elementary shifts $t_j$ in its definition are nontrivial.
\end{definition}

\begin{lemma}\label{lem:cost}
The value of this invariant is computed by the recursion
$$
\nu_k(\ee)=
\begin{cases}
0,&u(\ee)+\inv(\ee)=0,\\
1+\min\limits_{\tailop_i(\ee)\ne\ee}\nu_k(\tailop_i(\ee)),&u(\ee)+\inv(\ee)>0.
\end{cases}
$$
This implies the inequality
$$
\left\lceil\frac{u(\ee)+\inv(\ee)}3\right\rceil\le\nu_k(\ee)\le u(\ee)+\inv(\ee).
$$
\end{lemma}
\begin{proof}
The recursion is just a rewriting of the definition. Every nontrivial Prym elementary shift decreases $u+\inv$ by one, two, or three. This is a consequence of their definition as a composition of at most three elementary shifts, together with the fact that each nontrivial elementary shift reduces $u+\inv$ by exactly $1$, see \cite[Proposition 1.16]{BudHaburcak2026PointedHurwitz}. The two bounds follow by counting the decrease of $u+\inv$: Each Prym elementary transformation decreases $u+\inv$ by at least one and at most $3$, hence we need at least $\left\lceil\frac{u(\ee)+\inv(\ee)}3\right\rceil$ and at most $u(\ee)+\inv(\ee)$ steps to get from $\ee$ to $\ee_{\mathrm{in}}$. 
\end{proof}

\subsection{Numerical estimates of the dimension}
For $0\le i\le k-1$, define
$$
R_i(\ee) \coloneqq \#\{a\in\aa(\ee):a\ge r+2+i\},
$$
the number of entries in $\aa(\ee)$ greater or equal to $r+2+i$. Equivalently this is the same as
\[R_i(\ee)=\sum_{j=0}^{2k-1}
\max\left\{e_j-\left\lceil\frac{r+2+i-j}{2k}\right\rceil+1,0\right\}. \]

In fact, the values $R_i(\ee)$ are well-behaved with respect to the Prym elementary shifts, which allows us to estimate $\nu_k(\ee)$.

\begin{lemma}\label{lem:cuts}
If $j\ne i$, the Prym elementary shift $\tailop_j$ leaves $R_i$ unchanged. The shift $\tailop_i$ decreases $R_i$ by at most one and never increases it. Consequently,
$$
\nu_k(\ee)\geq \sum_{i=0}^{k-1}R_i(\ee)
=\sum_{a\in\aa(\ee)}\min\{k,\max\{a-r-1,0\}\}.
$$
\end{lemma}
\begin{proof}
A Prym elementary shift changes $R_i$ only when a vanishing order crosses from $r+2+i$ to $r+1+i$. Its residue must therefore be $r+2+i$. But the only $\tailop_j$ that moves column $r+2+i$ one step to the left is $\tailop_i$, so for all $j \neq i$ we have
\[ R_i(\ee) = R_i(\tailop_j\ee).\]

For $1\leq i \leq k-2$, only one of the two elementary shifts in $\tailop_i =t_{r+1-i}\circ t_{r+2+i}$ can decrease the vanishing order $r+2+i$ by $1$. This implies 
\[R_i(\ee) - 1 \leq R_i(\tailop_i(\ee)) \leq R_i(\ee)\]

For $i=k-1$, the value of $R_{k-1}$ decreases when the entry $r+1+k$ is decreased. But $\tailop_{k-1} = t_{r+2+k}\circ t_{r+1+k} \circ t_{r+2+k}$ and only the middle elementary shift can decrease $R_{k-1}$. This implies the inequality
\[R_{k-1}(\ee) - 1 \leq R_{k-1}(\tailop_{k-1}(\ee)) \leq R_{k-1}(\ee).\]

When $i = 0$ and $\tailop_0 = t_{r+2}\circ t_{r+1}\circ t_{r+2}$, the number of vanishing orders greater or equal to $r+3$ remains unchanged. As such, applying this Prym elementary shift reduces $R_0$ by at most $1$, and so we have
\[R_0(\ee) - 1 \leq R_0(\tailop_0(\ee)) \leq R_0(\ee).\]

At the initial vector $\ee_{\mathrm{in}}$, we have 
\[ \sum_{i=0}^{k-1}R_i(\ee_{\mathrm{in}}) = 0. \]
Furthermore, we have seen that every Prym elementary transformation reduces the value of $\sum_{i=0}^{k-1}R_i$ by at most one. This implies our required inequality 
\[ \nu_k(\ee)\ge\sum_{i=0}^{k-1}R_i(\ee). \]
The last equality simply counts the contribution of each entry $a \in a(\Vec{e})$. The element $a$ contributes with $1$ to $R_i$ if $a \geq r+2+i$. Summing up the contributions of $a$ to $R_i$ for $0 \leq i \leq k-1$ we obtain the equality 
\[ \sum_{i=0}^{k-1}R_i(\ee)
=\sum_{a\in\aa(\ee)}\min\{k,\max\{a-r-1,0\}\}.\]
\end{proof}

\begin{corollary}\label{cor:sectioncost}
If $\aa(\ee)$ has at least $s$ entries greater than or equal to $r+2$, then
$$
\nu_k(\ee)\ge\sum_{i=0}^{k-1}\max\{s-i,0\}
=\sum_{j=1}^{s}\min\{j,k\}.
$$
\end{corollary}
\begin{proof}
At most $i$ distinct entries can lie in $\{r+2,\ldots,r+i+1\}$, so $R_i\ge\max\{s-i,0\}$. The corollary is a consequence of Lemma \ref{lem:cuts}.
\end{proof}

\section{Dimension bounds for ramified Hurwitz-Prym-Brill-Noether loci}
\label{sec:replacement-pointed}

Let $f:\widetilde C\to C$ be a generic element of $\mathcal P_{g,2}[k]^{\mathrm{prim}}$, with the two ramification points $P$ and $Q$ ordered. We will look at the pointed Hurwitz-Prym-Brill-Noether loci
$U^{\vec e}(f,P)$, and estimate their dimension in terms of the invariants appearing in the previous section. 

\begin{theorem}\label{thm:replacement-pointed}
	Fix $g\geq1$, $k\geq2$ and let $\vec e\in\mathbb Z_{\geq0}^{2k}$.
	For a general $f\in\mathcal P_{g,2}[k]^{\mathrm{prim}}$ with a chosen
	ramification point $P$, we have the inequality 
\[ 	\dim U^{\vec e}(f,P)\leq g-\nu_k(\vec e).\]
In particular, $U^{\vec e}(f,P)=\varnothing$ if $\nu_k(\vec e)>g$. 
\end{theorem}

\begin{proof}
	We argue by induction on $g$, keeping the value $r = |\Vec{e}| + 2k-1$ fixed.
	For $g=1$, write $f:\widetilde E\to E$, with ramification points
	$P,Q$ above $p,q$, and consider 
	$L=A((r+2)P)$ a line bundle satisfying $A\in P_f=\ker\operatorname{Nm}_f$.
	The Riemann-Roch Theorem gives
$$
		a(L,P)=
		\begin{cases}
			(0,1,\ldots,r),& \ \textrm{if} \ A\not\simeq\mathcal O_{\widetilde E},\\
			(0,1,\ldots,r-1,r+2),& \ \textrm{when} \ A\simeq\mathcal O_{\widetilde E}.
		\end{cases}
$$
	Indeed, $A(P)$ is effective precisely when $A$ is trivial: an
	effective divisor of degree one with norm $p$ must be $P$.
	Moreover, $A(2P)$ cannot be canonical, since its norm is
	$\mathcal O_E(2p)$, whereas
	$\operatorname{Nm}_f\omega_{\widetilde E}
	\simeq\mathcal O_E(p+q)$ and $p\ne q$.
	The remaining vanishing orders are implied by the Riemann-Roch Theorem.
	
	The initial induction step then follows. For the initial profile $a(\vec e_{\mathrm{in}})=(0,\ldots,r)$ we have 
	\[ U^{\vec e}(f,P) = P_f, \ \textrm{and} \ \nu_k(\Vec{e}_{\mathrm{in}}) = 0. \]
	When $\Vec{f}$ is the vector satisfying $\textbf{a}(\Vec{f}) = (0,1,\ldots,r-1,r+2)$ we have  
	$$U^{\vec f}(f,P) = \{ \mathcal{O}_{\widetilde{E}}((r+2)\cdot P)\} \ \textrm{and} \ \nu_k(\Vec{f}) = 1 \ \textrm{since} \ B_0(\Vec{f}) = \ee_{\mathrm{in}}.$$
	All other loci are empty. This concludes the base case.

	Assume the statement is true in genus $g-1$. Applying Corollary \ref{cor:recursion} with a general lower-genus cover
	$f_X$ gives
	\[
	\dim U^{\vec e}(f,P)
	\leq\max\left\{
	1+\dim U^{\vec e}(f_X,Q),\
	\max_{0\leq i\leq k-1}
	\dim U^{B_i(\vec e)}(f_X,Q)
	\right\}.
	\]
	By Lemma \ref{lem:cost},
	\[
	\nu_k(B_i(\vec e))\geq\nu_k(\vec e)-1
	\qquad \forall \ 0\leq i\leq k-1.
	\]
	 The induction hypothesis
	therefore bounds the two types of terms by
	\[
	1+(g-1-\nu_k(\vec e))=g-\nu_k(\vec e),\qquad
	g-1-\nu_k(B_i(\vec e))\leq g-\nu_k(\vec e).
	\]
	This is what we wanted to prove. If $\nu_k(\vec e)>g$, every lower genus locus in the degeneration is empty by induction, so the same holds for $U^{\vec e}(f,P)$.
\end{proof}

\begin{corollary}\label{cor:replacement-computable}
	Under the hypotheses of Theorem \ref{thm:replacement-pointed},
$$
		\dim U^{\vec e}(f,P)
		\leq g-\max\left\{
		\left\lceil\frac{u(\vec e)+\operatorname{inv}(\vec e)}{3}\right\rceil,
		\sum_{i=0}^{k-1}R_i(\vec e)
		\right\}.
$$
	If the maximum exceeds $g$, the pointed locus is empty.
\end{corollary}

\begin{proof}
	Combine Theorem \ref{thm:replacement-pointed} with Lemma \ref{lem:cost} and Lemma \ref{lem:cuts}.
\end{proof}

In fact, the norm condition restricts the vectors $\Vec{e}$ that can occur as complete
vanishing sequences in Theorem \ref{thm:replacement-pointed}. For $n=r+2>2g+2k$, the  Riemann-Roch Theorem implies that replacing $M(nP)$ by
$M((n+1)P)$ increases each vanishing order by one and adds the
order zero. We may therefore take $n=2kb$ for some $b$ sufficiently large and write
$$
	\ee_b(\lambda) \coloneqq 
	(b-1+\lambda_1,\ldots,b-1+\lambda_{k-1},b-1,
	b-1-\lambda_{k-1},\ldots,b-1-\lambda_1,b-2)
$$
for some $\lambda\in\ZZ^{k-1}$ with $|\lambda_i|\leq b-1$.

\begin{proposition}\label{prop:prym-symmetry}
	Let $f\in\mathcal P_{g,2}[k]^{\textrm{prim}}$, $M\in P_f$ and $L=M(nP)$.
	Writing $A=a(M,P)\subseteq\{0,\ldots,2g-2\}$ for the vanishing orders at $P$ of $H^0(\widetilde{C}, M)$. We then have
	\[
	a(L,P)=
	\bigl(\{0,\ldots,n-2\}\setminus\{n-2-j \ \mid\ j\in A\}\bigr)
	\cup\{n+j \ \mid \ j\in A\}.
	\]
	In particular, $a(L,P)=\aa(\ee_b(\lambda))$ for a unique $\lambda\in\ZZ^{k-1}$ with $|\lambda_i|\leq b-1$.
\end{proposition}

\begin{proof}
	Let $\iota$ be the involution of $f$. The norm condition and
	Riemann-Hurwitz Theorem give
	\[
	\omega_{\widetilde C}\simeq M\otimes\iota^*M(P+Q).
	\]
	Our result will follow from repeated applications of the Riemann-Roch Theorem, together with the fact that $h^0(\widetilde{C}, L) = h^0(\widetilde{C},\iota^* L)$ for any line bundle $L$ on $\widetilde{C}$. 
	 
	Since $\iota$ fixes $P$ and $Q$, the Riemann-Roch Theorem gives
	\[
	h^0(M(P))=h^0(M(Q))\qquad \textrm{and} \qquad
	h^0(M(P+Q))=h^0(M)+1.
	\]
	Notice that the norm of $M(P)$ is $\omega_C(p)$, and since there exists no global section of $\omega_C(p)$ with unique pole at $p$, it follows that all global sections of $M(P)$ vanish at $P$. An analogous argument works for $Q$ instead of $P$ and we obtain $H^0(\widetilde{C}, M) = H^0(\widetilde{C}, M(P)) = H^0(\widetilde{C}, M(Q))$. 
	  
	For $j\ge0$, the Riemann-Roch Theorem gives
	\[
	h^0(M((j+1)P))
	=j+h^0(M(-jP+Q))
	=j+h^0(M(-jP)).
	\]
	Thus $n-1$ is not a vanishing order of $L$ at $P$.
	For $0\le j\le n-2$, taking successive differences gives 	
    $$h^0(M((j+2)P))-h^0(M((j+1)P)) = 1-\bigl(h^0(M(-jP))-h^0(M(-(j+1)P))\bigr).$$
	This implies that 
	\[
	n-2-j\in a(L,P)\quad\Longleftrightarrow\quad
	j\notin A.
	\]
	Furthermore, the orders of $L$ that are at least $n$ are precisely $n+j$ for $j\in A$, simply because $L$ is a twist of $M$ with $\OO_{\widetilde C}(nP)$.
	
	Since $2kP$ is a fiber of $h\circ f$, the sequence is
	$2k$-admissible, see \cite[Proposition 1.6]{BudHaburcak2026PointedHurwitz}. The condition 	\[
	n-2-j\in a(L,P)\quad\Longleftrightarrow\quad
	j\notin A \ \textrm{for all} \ 0\leq j \leq n-2
	\]
	implies that: for $0\leq j \leq n-2$, if $n-2-j$ is the largest element in one of the $2k$ columns, then so is $n+j-2k$. 
	
	Denote by $\Vec{e} = (e_0, e_1,\ldots, e_{2k-1})$ the vector satisfying $a(\Vec{e}) = a(L,P)$ and recall that $n = 2kb$. The condition above immediately imply the that 
	\[ e_i + e_{2k-2-i} = 2b-2 \qquad \textrm{for every} \ 0\leq i \leq k-2.\] 
	Since $e_i$ are all non-negative, this implies 
	$$\Vec{e} = (b-1+\lambda_1,\ldots,b-1+\lambda_{k-1},e_{k-1},
	b-1-\lambda_{k-1},\ldots,b-1-\lambda_1,e_{2k-1})$$
	for some $\lambda_1, \ldots, \lambda_{k-1}$ satisfying $|\lambda_i| \leq b-1$ for all $1\leq i \leq k-1$. 
	
	Lastly, we want to prove that $e_{k-1} = b-1$ and $e_{2k-1} = b-2$. We will use the condition 
	\[
	n-2-j\in a(L,P)\quad\Longleftrightarrow\quad
	j+n \notin a(L,P) \ \textrm{for all} \ 0\leq j \leq n-2,
	\]
	which is just a twisted restatement of the condition above. For $j = k-1$ this gives 
	\[ n - k-1 \in a(L,P) \quad\Longleftrightarrow\quad n + k-1 \notin a(L,P). \]
    Since $a(L,P)$ is $2k$-admissible, this immediately implies that $n-k-1$ is the highest element in column $k-1$. Using $n = 2kb$, this implies the equality 
    \[ 2ke_{k-1} + k-1 = 2kb - k-1 \Rightarrow e_{k-1} = b-1.  \]  	
    For $j = 2k-1$, we obtain 
    \[ n - 2k-1 \in a(L,P) \quad\Longleftrightarrow\quad n +2k-1 \notin a(L,P).\] 
    Furthermore $n-1 \notin a(L,P)$ since $h^0(\widetilde{C}, M(P)) = h^0(\widetilde{C}, M)$. The $2k$-admissibility then implies that $n-2k-1$ is the highest element in column $2k-1$ and hence 
    \[ 2ke_{2k-1} + 2k-1 = 2kb-2k-1 \Rightarrow e_{2k-1} = b-2.\]
    In particular, the vector $\Vec{e}$ has the required form. 
\end{proof}

We denote $\phi(x)=\max\{-x,x-1\}$ and set
\[
d_k(\lambda) \coloneqq \sum_{i=1}^{k-1}\phi(2\lambda_i)
+\sum_{1\le i<j\le k-1}
\bigl(\phi(\lambda_i-\lambda_j)
+\phi(\lambda_i+\lambda_j)\bigr).
\]

\begin{theorem}\label{thm:prym-dimension}
	Let $f$ be general in $\mathcal P_{g,2}[k]^{\mathrm{prim}}$.
	For $\lambda$ as in Proposition \ref{prop:prym-symmetry}, we have $\nu_k(\ee_b(\lambda))=d_k(\lambda)$. In particular, when $U^{\ee_b(\lambda)}(f,P)$ is non-empty, its dimension satisfies
	\[
	\dim U^{\ee_b(\lambda)}(f,P) \leq g-d_k(\lambda).
	\]

\end{theorem}

\begin{proof}
	By Definition~\ref{def:Prym-shift}, the nontrivial Prym
	elementary shifts act on $\lambda$ as follows.
	\[
	\begin{array}{lll}
		\tailop_0 & \lambda_1\mapsto 1-\lambda_1
		& \lambda_1>0,\\[3pt]
		\tailop_i & (\lambda_i,\lambda_{i+1})\mapsto
		(\lambda_{i+1},\lambda_i)
		& \lambda_i<\lambda_{i+1},\quad 1\le i<k-1,\\[3pt]
		\tailop_{k-1} & \lambda_{k-1}\mapsto-\lambda_{k-1}
		& \lambda_{k-1}<0.
	\end{array}
	\]
	For a middle shift only the contribution of
	$\phi(\lambda_i-\lambda_{i+1})$ changes, decreasing by one.
	When we apply $\tailop_0$, the semi-invariant $d_k$ decreases by one, since we can apply $\phi(1-x)=\phi(x)$ to obtain
	\[ \phi(\lambda_1-\lambda_j)
	+\phi(\lambda_1+\lambda_j) = \phi (1-\lambda_1-\lambda_j) + \phi (1-\lambda_1 + \lambda_j) \]
	and we also have $\phi(2\lambda_1) = 2\lambda_1-1 = \phi(2-2\lambda_1) +1$. Lastly, when we apply $\tailop_{k-1}$, the semi-invariant $d_k$ decreases by one since we have $\phi(2\lambda_{k-1}) = -2\lambda_{k-1}  = \phi(-2\lambda_{k-1}) +1$ and all other terms remain unchanged. 
	
	All shifts are trivial precisely when
	\[
	0\ge\lambda_1\ge\cdots\ge\lambda_{k-1}\ge0,
	\]
	that is, at the initial vector for which $d_k$ gives $0$. This proves the formula
	for $\nu_k$.
	Finally, the dimension estimate 
	\[
	\dim U^{\ee_b(\lambda)}(f,P) \leq g-d_k(\lambda).
	\]
	is an immediate consequence of Theorem \ref{thm:replacement-pointed}.
\end{proof}
\color{black}
\subsection{Unpointed Ramified Hurwitz-Prym-Brill-Noether loci}
\label{sec:replacement-unpointed}

For $f:\widetilde C\to C$ in
$\mathcal R_{g,2}[k]^{\mathrm{prim}}$ and $s \geq 1$, we consider the Hurwitz-Prym-Brill-Noether locus
\[
V^{s-1}(f)=\{M\in P_f:h^0(\widetilde C,M)\geq s\}.
\]
An upper bound for its dimension is an immediate consequence of Theorem \ref{thm:replacement-pointed} and Corollary \ref{cor:sectioncost}. 
\begin{corollary}\label{cor:replacement-unpointed}
	For a general $f\in\mathcal R_{g,2}[k]^{\mathrm{prim}}$ and any
	integer $s\geq1$,
$$
		\dim V^{s-1}(f)\leq g-\sum_{j=1}^{s}\min(j,k).
$$
	The locus is empty if the sum exceeds $g$. Equivalently, the upper
	bound is
$$
		\begin{cases}
			\displaystyle g-\frac{s(s+1)}2,&\quad \textrm{if} \ 1\leq s\leq k,\\[6pt]
			\displaystyle g-ks+\frac{k(k-1)}2,&\quad \textrm{when} \ s\geq k.
		\end{cases}
$$
\end{corollary}

\begin{proof}
	Fix $r>2g+2k-2$. We let $P$ be one of the two marked
	ramification points and set
	$\tau(M)=M((r+2)P)$ for all line bundles $M \in P_f$. Then the complete vanishing
	sequence of $\tau(M)$ at $P$ is $a(\vec e)$ for some
	$\vec e\in\mathbb Z_{\geq0}^{2k}$ with $|\vec e|=r-2k+1$.
	For this actual profile,
	\[
	h^0(\widetilde C,M)
	=\#\{a\in a(\vec e):a\geq r+2\}=R_0(\vec e).
	\]
	
	Conversely, if $L\in U^{\vec e}(f,P)$, we always have the inequality $h^0(L(-(r+2)P))\geq R_0(\vec e)$.
	Hence, we have the set-theoretic equality
	\[	\tau\bigl(V^{s-1}(f)\bigr)
	=\bigcup_{\substack{
			\vec e\in\mathbb Z_{\geq0}^{2k},\ |\vec e|=r-2k+1\\
			R_0(\vec e)\geq s}}
	U^{\vec e}(f,P). \]

	For every vector occurring in the right-hand-side,
	Corollary \ref{cor:sectioncost} gives
	\[
	\nu_k(\vec e)\geq\sum_{j=1}^{s}\min\{j,k\}.
	\]
	Applying Theorem \ref{thm:replacement-pointed} to each term proves
	the required inequality and the emptiness assertion.
\end{proof}

\begin{remark}
	Artificial Intelligence claims that the dimension estimates in 
	Theorem \ref{thm:prym-dimension} and Corollary 
	\ref{cor:replacement-unpointed} are sharp and proposes a proof 
	analogous to that of Proposition \ref{prop:lowerbound}, by studying 
	deformations of quadratic bundles on $\PP^1$ equipped with a 
	self-dual flag. Furthermore, it proposes to establish nonemptiness 
	via an intersection-theoretic computation on the Prym variety $P_f$.
\end{remark}
\section{Dimension bounds for Hurwitz-Prym-Brill-Noether loci}

\subsection{Lowerbound}\label{subsec:etale-lower-bound}
Let $f \colon  \widetilde{C} \rightarrow C$ be any element of $\mathcal{R}_g$ that admits a $k \colon 1$ map $h\colon C\rightarrow \mathbb{P}^1$. We then consider the (translations) of the Prym variety $P_f$ defined as 
\[ P_f = \{ L \in \mathrm{Pic}^{2g-2}(\widetilde{C}) \ \mid \ Nm_fL \cong \omega_C \}. \]
This locus consists of two irreducible components of dimension $g-1$, distinguished by the parity of $h^0(\widetilde{C}, L)$, see \cite{MumfordPrym}.
We denote by $U^{\Vec{e}}(f,h)$ the locus of line bundles $L$ in $P_f$ with this exact splitting type. Remark that on this locus we have $h^0(\widetilde C,L)=\sum_{i=1}^k e_i$, so $\Vec{e}$ determines the Prym component containing it. Furthermore, we denote 
\[c(\Vec{e}) \coloneqq h^1(\mathbb{P}^1, \wedge^2(\mathcal{O}_{\mathbb{P}^1}(\Vec{e}) \oplus \mathcal{O}_{\mathbb{P}^1}(-\Vec{e}))) = \sum_{i>j} \left( \max\{e_i + e_j-1,0\} +  \max\{e_i - e_j-1,0\} \right).\]

By \cite[Proposition 8.4 and Theorem 9.2]{Ramanathan1983}, the orthogonal bundle $F_{\Vec{e}}$ admits a versal deformation with smooth
pointed base $(S_{\Vec{e}},0)$. Its tangent space at $0$ can be understood in terms of the sheaf of skew endomorphisms of $F_{\Vec{e}}$, and is identified with 
$H^1(\PP^1,\wedge^2F_{\Vec{e}})$, see \cite[Section 3.6]{Serman2012}. In particular, this implies $\dim S_{\Vec{e}}=c(\Vec{e})$.

This versal deformation satisfies the following \textbf{universal property}: For every pointed scheme $(R,r_0)$ and every family of
orthogonal bundles $\mathcal{E} \to R \times \mathbb{P}^1$ with
$\mathcal{E}_{r_0} \simeq F_{\Vec{e}}$, there exist an \'etale neighborhood
\[
p \colon (R',r'_0) \longrightarrow (R,r_0)
\]
and a morphism $g \colon (R',r'_0) \to (S_{\Vec{e}},0)$ such that
\[
(p \times \mathrm{id}_{\mathbb{P}^1})^* \mathcal{E}
\;\cong\;
(g \times \mathrm{id}_{\mathbb{P}^1})^* \mathcal{U}
\]
as orthogonal bundles on $R' \times \mathbb{P}^1$. Here $\mathcal{U}$ is the versal family of orthogonal bundles on $S_{\Vec{e}}\times\mathbb{P}^1$, with $\mathcal{U}_0\cong F_{\Vec{e}}$.
\begin{proposition} \label{prop:lowerbound} Every irreducible component $Z$ of $U^{\Vec{e}}(f,h)$ satisfies 
	\[ \dim Z \geq g-1- c(\Vec{e}). \] 
\end{proposition} 
 \begin{proof}
 	We consider a Poincar\'e bundle $\mathcal{L}$ on $\widetilde{C} \times \mathrm{Pic}^{2g-2}(\widetilde{C})$ which we push-forward via the map 
 	\[ \widetilde{C} \times P_f \xrightarrow{(h\circ f) \times id} \mathbb{P}^1\times P_f.\]
 	Then the push-forward $(h\circ f \times id)_*\mathcal{L}$ is a rank $2k$ vector bundle admitting locally a non-degenerate symmetric bilinear form 
 	\[ (h\circ f \times id)_*\mathcal{L}\otimes p_1^*\mathcal{O}_{\mathbb{P}^1}(1) \times (h\circ f \times id)_*\mathcal{L}\otimes p_1^*\mathcal{O}_{\mathbb{P}^1}(1) \rightarrow \mathcal{O}_{\mathbb{P}^1\times P_f}.\] 
 	
 	We apply the \textbf{universal property} above for a generic element $[L_0]$ of a component $Z$ of $U^{\Vec{e}}(f,h)$ and an open neighborhood $U$ of $[L_0]$ in $P_f$. There exists an \'etale neighborhood $p\colon U' \rightarrow U$ of $[L_0]$, and a morphism $g\colon U' \rightarrow S_{\Vec{e}}$ such that 
 	\[
 	(p \times \mathrm{id}_{\mathbb{P}^1})^* \left((h\circ f \times id)_*\mathcal{L}\otimes p_1^*\mathcal{O}_{\mathbb{P}^1}(1)\right)
 	\;\cong\;
 	(g \times \mathrm{id}_{\mathbb{P}^1})^* \mathcal{U}.
 	\]
 	We consider the subspace $T_{\Vec{e}}$ of $S_{\Vec{e}}$ parametrizing the points where the orthogonal bundle is isomorphic with $F_{\Vec{e}}$, i.e. 
 	\[ T_{\Vec{e}} = \{t\in S_{\Vec{e}} \ \mid \ \mathcal{U}_t  \cong F_{\Vec{e}} \} .\]
 	By the definition of the versal family, we know that $0 \in T_{\Vec{e}}$, so we have the codimension inequalities 
 	\[ c(\Vec{e}) \geq \mathrm{codim}( T_{\Vec{e}};  S_{\Vec{e}}) \geq \mathrm{codim}( g^{-1}(T_{\Vec{e}});  U') = \textrm{codim}(Z, P_f).   \]
 	This implies the required dimension lower-bound
 	\[ \dim Z \geq g-1- \sum_{i>j} \left( \max\{e_i + e_j-1,0\} +  \max\{e_i - e_j-1,0\} \right). \] 
 \end{proof}

 For every splitting type, the proposition gives the
 lower-bound direction of \cite[Conjecture 1.5]{Jensen2026GeneralCovers}
 in the range $k\geq 2$, whenever the locus $U^{\Vec{e}}(f,h)$ is non-empty. 
 
\subsection{The upper bound}\label{subsec:etale-upper-bound}

Our goal is to prove the upper bound predicted by Jensen
\cite[Conjecture 1.4]{Jensen2026GeneralCovers}, namely that
for a general tower
\[
\widetilde C\xrightarrow{f}C\xrightarrow{h}\PP^1,
\]
where $f$ is an \'etale double cover and $h$ has degree
$k\geq 3$, we have
\[
\dim V^r(C,f)\leq g-1-\sum_{j=1}^r\min\{j,k-1\}.
\]
We will in fact obtain upper bounds for the dimensions of
the individual splitting loci $U^{\Vec e}(f,h)$ introduced
in the previous subsection.

The idea is to degenerate the \'etale double cover to an
element of the boundary divisor $\Delta_0^{\mathrm{ram}}$.
Passing to the normalization, we obtain a smooth double
cover branched at two points. This allows us to use the
results of the previous sections concerning the vanishing
orders of linear series at a ramification point.

There is, however, an additional constraint imposed by
the degree $k$ map to $\PP^1$: Since the two points lying
over the node of the base curve must belong to the same
fiber of this map, neither of them can be totally ramified.
We therefore choose the degeneration so that one of these
points has the largest possible ramification index, namely
$k-1$.

\begin{setting}\label{setting:etale-boundary}
	Let $B$ be the spectrum of a discrete valuation ring over
	$\CC$, with generic point $\eta$ and closed point $0$.
	Consider a family of towers
	\[
	\widetilde{\mathcal C}
	\xrightarrow{\mathfrak f}\mathcal C
	\xrightarrow{\mathfrak h}\PP^1_B,
	\]
	where $\widetilde{\mathcal C}$ and $\mathcal C$ are flat
	projective families of curves over $B$, $\mathfrak f$ is
	a family of admissible double covers and $\mathfrak h$ is
	finite of degree $k\geq 3$. 
	
	We assume that the generic fiber consists of a connected
	\'etale double cover $f_\eta$ of a smooth curve $C_\eta$
	of genus $g\geq 2$ and a simply branched map $h_\eta$. The special fiber $f_0$ lies in $\Delta_0^{\mathrm{ram}}$, with both $\widetilde C_0$ and $C_0$ irreducible and
	having a unique node. We require that $h_0$ have local
	degrees $k-1$ and $1$ along the two branches of the node
	of $C_0$.
\end{setting}

Consider the commutative diagram obtained by normalizing
the two curves in the special fiber
\[
\begin{tikzcd}
	\widetilde C_\nu
	\arrow[r,"f_\nu"]
	\arrow[d,"\nu"']
	& C_\nu
	\arrow[r,"h_\nu"]
	\arrow[d,"\nu_C"']
	& \PP^1 \arrow[d,equal] \\
	\widetilde C_0
	\arrow[r,"f_0"']
	& C_0
	\arrow[r,"h_0"']
	& \PP^1.
\end{tikzcd}
\]
Denote by $P,Q\in\widetilde C_\nu$ and $p,q\in C_\nu$
the preimages of the respective nodes, labeled so that
$f_\nu(P)=p$ and $f_\nu(Q)=q$. Then
\[
\widetilde C_0=\widetilde C_\nu/(P\sim Q),
\qquad
C_0=C_\nu/(p\sim q).
\]
The induced double cover $f_\nu$ is branched exactly
at $p$ and $q$, and the genera of the two curves are
\[
g(C_\nu)=g-1,\qquad g(\widetilde C_\nu)=2g-2.
\]
By our choice of degeneration, there exists a point
$z\in\PP^1$ such that
\[
h_\nu^*(z)=(k-1)p+q.
\]
Consequently, the composition $\rho_\nu=h_\nu\circ f_\nu$
satisfies
\[
\rho_\nu^*(z)=(2k-2)P+2Q.
\]
For $t\in\{\eta,0\}$, write $\rho_t=h_t\circ f_t$ and
denote by $A_t=\rho_t^*\OO_{\PP^1}(1)$ the line bundle associated to the induced pencil on
$\widetilde C_t$. Its pullback to the normalization of
the special fiber is
\[
A\coloneqq\nu^*A_0
\cong\OO_{\widetilde C_\nu}((2k-2)P+2Q).
\]

The advantage of this choice is that lower bounds on
the number of sections of the twists $L\otimes A^{-n}$
give vanishing conditions at the single ramification
point $P$. Indeed, for every $n\geq0$, we have
\[
h^0(\widetilde C_\nu,L(-(2k-2)nP))
\geq h^0(\widetilde C_\nu,L\otimes A^{-n}).
\]
We will use this observation to translate the splitting
conditions on the generic fiber into pointed
Prym-Brill-Noether conditions on the normalization of the central fiber.

Finally, since
$\nu_C^*\omega_{C_0}\cong\omega_{C_\nu}(p+q)$,
the relevant norm fiber on the normalization is
$$
	\mathcal T\coloneqq
	\Nm_{f_\nu}^{-1}\bigl(\omega_{C_\nu}(p+q)\bigr)
	\subseteq\Pic^{2g-2}(\widetilde C_\nu).
$$
As $f_\nu$ is ramified, this is a torsor under the
Prym variety of $f_\nu$, and hence is connected of
dimension $g-1$.

We next describe how the two components of the canonical
norm fiber of $f_\eta$ specialize and relate their spaces
of sections to those of line bundles in $\mathcal T$.

Let $\Vec e=(e_1,\ldots,e_k)$ be a splitting type (with all entries non-negative) and
consider the Hurwitz-Prym-Brill-Noether locus $ U^{\Vec e}(f_\eta,h_\eta)$, defined by the rank conditions
\[
h^0(\widetilde C_\eta,L_\eta\otimes A_\eta^{-n})
=\sum_{i=1}^k\max\{e_i-n,0\}
\qquad\textrm{for all }n\geq0.
\]

We want to understand which conditions on a line bundle
$L\in\mathcal T$ are imposed by the requirement that $L$
be the pullback to the normalization of a limit of line
bundles in $U^{\Vec e}(f_\eta,h_\eta)$. 

For $t\in\{\eta,0\}$, denote by $P_{f_t}^\epsilon$ the component of $\Nm_{f_t}^{-1}(\omega_{C_t})$ parametrizing
line bundles whose number of sections has parity $\epsilon\in\{0,1\}$. 	In Setting \ref{setting:etale-boundary}, after an
\'etale base change, each $P_{f_\eta}^\epsilon$ extends
to a proper family $\mathcal P^\epsilon$ over $B$,
with special fiber $P_{f_0}^\epsilon$.
Furthermore, pullback to the normalization induces
an isomorphism
\[
\Phi_\epsilon\colon P_{f_0}^\epsilon
\xrightarrow{\sim}\mathcal T,\qquad
L_0\longmapsto\nu^*L_0.
\]

\begin{lemma}\label{lem:etale-normalized-sections}
	Let $L_0\in P_{f_0}^\epsilon$ be a specialization of
	$L_\eta\in P_{f_\eta}^\epsilon$ and set $L=\nu^*L_0$.
	Then, for every $n\geq0$, we have
	\[
	h^0(\widetilde C_\eta,L_\eta\otimes A_\eta^{-n})
	\leq h^0(\widetilde C_0,L_0\otimes A_0^{-n})
	\leq h^0(\widetilde C_\nu,L\otimes A^{-n}).
	\]
\end{lemma}

\begin{proof}
	After a base change if necessary, let $\mathcal L$ be a
	line bundle on $\widetilde{\mathcal C}$ specializing
	$L_\eta$ to $L_0$. Set
	\[
	\mathcal A\coloneqq
	(\mathfrak h\circ\mathfrak f)^*\OO_{\PP^1_B}(1).
	\]
	Since $\mathcal A$ restricts to $A_\eta$ and $A_0$ on
	the generic and special fibers, respectively, the first
	inequality follows by applying the Semicontinuity Theorem
	\cite[Theorem III.12.8]{Hartshorne} to the line bundle
	$\mathcal L\otimes\mathcal A^{-n}$.
	
	For the second inequality, observe that
	\[
	\nu^*(L_0\otimes A_0^{-n})\cong L\otimes A^{-n}.
	\]
	Since $\nu$ is an isomorphism away from the node,
	a global section is uniquely determined by its pullback
	to the normalization. Hence we have a natural inclusion
	\[
	H^0(\widetilde C_0,L_0\otimes A_0^{-n})
	\hookrightarrow
	H^0(\widetilde C_\nu,L\otimes A^{-n}),
	\]
	which proves the second inequality.
\end{proof}

In particular, if $L_\eta\in U^{\Vec e}(f_\eta,h_\eta)$,
then its specialization, pulled back to the normalization,
satisfies
\[
h^0(\widetilde C_\nu,L\otimes A^{-n})
\geq\sum_{i=1}^k\max\{e_i-n,0\}
\qquad\textrm{for every }n\geq0.
\]
We denote the value on the right-hand-side
\[
 s_{\Vec{e}}(n)=\sum_{i=1}^k\max\{e_i-n,0\}\qquad \textrm{for all} \ n\geq 0.
\]
For $t\in\{\eta,0\}$, we consider the closed locus
\[
W^{\Vec e}(f_t,h_t)=
\bigl\{M\in P_{f_t} \mid
h^0(M\otimes A_t^{-n})\geq s_{\Vec e}(n)
\text{ for }0\leq n<e_k\bigr\}.
\]
On the normalization, we impose the same inequalities on
the whole norm fiber $\mathcal T$, setting
\[
W_{\mathrm{ram}}^{\Vec e}(f_\nu,h_\nu)=
\bigl\{L\in\mathcal T \mid
h^0(L\otimes A^{-n})\geq s_{\Vec e}(n)
\text{ for }0\leq n<e_k\bigr\}.
\]
The remaining inequalities are automatic since
$s_{\Vec e}(n)=0$ for $n\geq e_k$.
\begin{theorem}\label{thm:etale-ramified-comparison}
In Setting \ref{setting:etale-boundary}, we have the inequality 
$$
 \dim U^{\Vec{e}}(f_\eta,h_\eta)
 \le\dim W^{\Vec{e}}(f_\eta,h_\eta)
 \le\dim W_{\mathrm{ram}}^{\Vec{e}}(f_\nu,h_\nu).$$
We use the convention $\dim\varnothing=-\infty$.
\end{theorem}
\begin{proof} The locus $U^{\Vec{e}}(f_\eta,h_\eta)$ is defined by open conditions inside of $W^{\Vec{e}}(f_\eta,h_\eta)$ and so is an open in one of its components. Furthermore, Lemma \ref{lem:etale-normalized-sections} and upper-semicontinuity of fiber dimension implies
	\[
	\dim W^{\Vec e}(f_\eta,h_\eta)
	\leq\dim W^{\Vec e}(f_0,h_0) \leq \dim W_{\mathrm{ram}}^{\Vec e}(f_\nu,h_\nu).
	\]
This concludes the claim.
\end{proof}

\subsection{The ramified estimate}\label{subsec:ramified-estimate}

We bound the dimension of the ramified locus appearing in
Theorem \ref{thm:etale-ramified-comparison} by studying vanishing
at a single ramification point. Our goal is to use degeneration methods and upper-semicontinuity in order to obtain an estimate for the dimension of the Prym-Brill-Noether locus $W_{\mathrm{ram}}^{\Vec e}(f_\nu,h_\nu)$, corresponding to a ramified cover with gonality. 

\begin{setting} \label{setting:generick-1:1}
	Let $\widetilde C\xrightarrow{f}C\xrightarrow{h}\PP^1$ be a general tower with $f$ a double cover branched exactly at $p,q$ and $h$ of degree $k$ with $h^*(z)=(k-1)p+q$ for some $z\in \PP$. In this subsection $g=g(C)$, and hence $g(\widetilde C)=2g$. Write $P,Q$ for the two ramification points over $p,q$ and set
	\[
	A=(h\circ f)^*\OO_{\PP^1}(1)\simeq\OO_{\widetilde C}((2k-2)P+2Q),
	\qquad \mathcal T=\Nm_f^{-1}(\omega_C(p+q))\subset\Pic^{2g}(\widetilde C).
	\]
\end{setting}
In order to bound $\dim W_{\mathrm{ram}}^{\Vec{e}}(f,h)$, we will study the vanishing orders at $P$ of line bundles in this locus.

For $L$ in $W_{\mathrm{ram}}^{\Vec{e}}(f,h)$, we have $h^0(L(-(2k-2)nP))\geq h^0(LA^{-n})\ge s_{\Vec{e}}(n)$ for every $n\ge0$. Define $A_{2k-2}(\Vec{e})$ to be the integers in the set
\[
 \bigl\{(2k-2)n+j \ \mid\ 0\le j<k,\quad 0\le n<e_{k-j}\bigr\},
\]
arranged in increasing order. The largest $|\Vec{e}|$ vanishing orders of $L$ at $P$ dominate this list term by term. Indeed, for $0\le j<2k-2$, imposing $j$ further orders at $P$ costs at most $j$ sections, and all sections vanishing to order $(2k-2)(n+1)$ survive. This implies
\[
 h^0(L(-\bigl((2k-2)n+j\bigr)P))\ge
 \max\{s_{\Vec{e}}(n)-j,\ s_{\Vec{e}}(n+1)\}.
\]
The right-hand side counts the entries of $A_{2k-2}(\Vec{e})$ that are at least $(2k-2)n+j$, since row $n$ occupies the first $s_{\Vec{e}}(n)-s_{\Vec{e}}(n+1)$ residues.

Place $(2k-2)n+j$ in row $n$ of column $j$ and put the entries of $A_{2k-2}(\Vec{e})$ in this table, as in \cite[Example 1.3]{BudHaburcak2026PointedHurwitz} or Example \ref{example:elementary}. The first $k$ columns contain exactly $e_k\geq\cdots\geq e_1$ entries of $A_{2k-2}(\Vec{e})$. Recording each column by its highest occupied row gives the initial state
\[
 \bigl(e_k-1,\ldots,e_1-1,\underbrace{-\infty,\ldots,-\infty}_{k-2 \ \textrm{times}}\bigr).
\]
Here $-\infty$ marks an empty column, so we also replace $e_i-1$ by $-\infty$ whenever $e_i=0$. For any vanishing sequence $\Vec\alpha=(\alpha_0<\cdots<\alpha_r)$, we write
\[
 W^{\Vec\alpha}(f,P)=
 \{L\in\mathcal T \ \mid \ h^0(L(-\alpha_jP))\geq r+1-j
                       \text{ for }0\le j \leq r\}.
\]
The preceding count gives
\[
 \dim W_{\mathrm{ram}}^{\Vec e}(f,h)
 \le \dim W^{A_{2k-2}(\Vec e)}(f,P).
\]

\begin{setting}\label{setting:ramified-tail}
	For $g\geq2$, we consider a degeneration
	\[
	\widetilde X\cup_R\widetilde E
	\longrightarrow X\cup_r E,
	\]
	where $f_X:\widetilde X\to X$ is a double cover of a curve of
	genus $g-1$, branched at $r,q_X$, and $X$ admits a degree $k$
	map to $\PP^1$ with fiber $(k-1)r+q_X$.
	
	The elliptic curve $E$ admits a degree $(k-1)$ map to $\PP^1$, totally
	ramified at $p,r$, and we choose the double cover
	$f_E:\widetilde E\to E$ branched at these points so that
	$\OO_{\widetilde E}(P-R)$ has exact order $2k-2$, as in
	Lemma \ref{lemma:exacttorsion}. Before contraction, a rational tail attached at $q_X$ maps isomorphically to the same target component as $E$ and carries
	$q$ over the image of $p$.
\end{setting}

\paragraph{The elementary shifts on vanishing orders.}
In this subsection, the Prym elementary shifts in
Definition \ref{defi: correction vanishing} are used with $n=1$
and with $k$ replaced by $k-1$, since the aspect of the limit linear series on the elliptic component is
$M(P+(2g-1)R)$ and the torsion order of $\OO_{\widetilde E}(P-R)$ is $2k-2$.
For a vanishing sequence $\Vec\alpha = (\alpha_0,\ldots, \alpha_r)$, the new sequence
$\tailop_i\Vec\alpha$ is defined from
\[
\Rect\bigl((\alpha_j+2-\varepsilon_i(\alpha_j))_{j=0}^{r}\bigr),
\]
deleting its entries smaller than $2$, and subtracting $2$
from the remaining entries. Thus the number of required
orders can decrease; for example, $\tailop_0(0,1)=(0)$. With these definitions, we are now ready to estimate dimensions of ramified Prym-Brill-Noether loci with gonality: 

\begin{proposition}\label{prop:ramified-dimension-recursion} Consider a $1$-dimensional family of towers, with generic fiber $\widetilde C\xrightarrow{f}C\xrightarrow{h}\PP^1$ from Setting \ref{setting:generick-1:1} and special fiber as in Setting \ref{setting:ramified-tail}. For every list $\Vec\alpha = (\alpha_0,\ldots, \alpha_r)$ of required orders, we have the inequality of dimensions
$$
 \dim W^{\Vec\alpha}(f,P)
 \le \max\left\{
       1+\dim W^{\Vec\alpha}(f_X,R),\quad
       \max_{0\le i\le k-2}\dim W^{\tailop_i\Vec\alpha}(f_X,R)
     \right\}.
$$
On the right the vanishing conditions at $R$ are imposed in $\Nm_{f_X}^{-1}(\omega_X(r+q_X))$. Taking $\Vec\alpha=A_{2k-2}(\Vec e)$ gives the same upper bound for
$\dim W_{\mathrm{ram}}^{\Vec e}(f,h)$. 
\end{proposition}

\begin{proof}
	We consider the closure of $W^{\Vec\alpha}(f,P)$ in the proper
	relative Picard scheme of special multidegree $(2g-2,2)$ in the central fiber. 
	
	Let $(L_X,L_E)$ be an element of its special fiber. The norm condition is well-behaved with respect to degenerations, see \cite[Proposition 6.5.8]{EGA2}, and hence
	\[
	\Nm_{f_X}L_X\simeq\omega_X(r+q_X),\qquad
	\Nm_{f_E}L_E\simeq\OO_E(p+r).
	\]
	In particular, $L_E=M(P+R)$ for some $M\in P_{f_E}$.
	
	The defining conditions of $W^{\Vec\alpha}(f,P)$
	give a $g_{2g}^{r}$ with vanishing orders at least
	$\Vec\alpha$ at $P$. After base change, this specializes to a
	limit linear series \cite{limitlinearbasic} with aspects
	\[
	(L_X(2R),V_{\widetilde X}),\qquad
	(M(P+(2g-1)R),V_{\widetilde E}).
	\]
	Denote their vanishing orders at $R$ by $\cc$ and $\bb$,
	respectively.
	
	Applying Proposition \ref{prop:local} with $n=1$ and $k$
	replaced by $k-1$, together with the compatibility conditions
	at the node, we obtain
	\[
	b_{r-j}\leq
	2g-2-\alpha_j+\varepsilon_{M,1}(\alpha_j),
	\qquad
	c_j+b_{r-j}\geq2g.
	\]
	Consequently,
	\[
	\cc\geq
	\Rect\bigl((\alpha_j+2-\varepsilon_{M,1}(\alpha_j))
	_{j=0}^{r}\bigr).
	\]
	The sections of $V_{\widetilde X}$ with vanishing orders
	$c_j\geq2$ give independent sections of $L_X$ with vanishing
	orders $c_j-2$. Hence, by the definition of the operations
	$\tailop_i$ and Lemma \ref{lem:rectification}, we have
	\[
	L_X\in
	\begin{cases}
		W^{\Vec\alpha}(f_X,R),
		&\text{if } M\notin\bigcup_{i=0}^{k-2}\cZ_i,\\[4pt]
		W^{\tailop_i\Vec\alpha}(f_X,R),
		&\text{if } M\in\cZ_i.
	\end{cases}
	\]

	Since $\dim P_{f_E}=1$ and each $\cZ_i$ is a finite set of points by
	Lemma \ref{lem:Z}, upper semicontinuity of fiber dimension gives
	\[
	\dim W^{\Vec\alpha}(f,P)
	\leq\max\left\{
	1+\dim W^{\Vec\alpha}(f_X,R),\quad
	\max_{0\leq i\leq k-2}
	\dim W^{\tailop_i\Vec\alpha}(f_X,R)
	\right\}.
	\]
	
	The assertion for $W_{\mathrm{ram}}^{\ee}(f,h)$ follows from
	the inclusion preceding Setting \ref{setting:ramified-tail}.
\end{proof}

As a consequence of the previous proposition, we obtain an estimate for the ramified Prym-Brill-Noether loci with gonality. This is completely analogous to the use of Corollary \ref{cor:recursion} in order to prove the dimension results of Section \ref{sec:replacement-pointed}.

\begin{corollary}\label{cor:ramified-explicit-dimension}
	For any vanishing sequence $\Vec\alpha=(\alpha_0<\cdots<\alpha_r)$, we have
$$
		\dim W^{\Vec\alpha}(f,P)
		\le g-\sum_{j=0}^r\min\{\alpha_j,k-1\}.
$$
	The locus is empty if the sum exceeds $g$. In particular,
$$
		\begin{aligned}
			\dim W_{\mathrm{ram}}^{\Vec e}(f,h)
			&\le g-(k-1)s_{\Vec e}(1)
			-\binom{s_{\Vec e}(0)-s_{\Vec e}(1)}{2}\\
			&\leq g-\sum_{i>j}\max\{e_i+e_j-1,0\},
		\end{aligned}
$$
	and the locus is empty if the right-hand-side is negative.
\end{corollary}

\begin{proof} We first study how the value $\sum_{j=0}^r\min\{\alpha_j,k-1\}$ changes after we apply a Prym elemenary shift to the vanishing sequence $\Vec\alpha$. We claim that, for every $0\le i\le k-2$, we have
$$
		\sum_{a\in\tailop_i\Vec\alpha}\min\{a,k-1\}
		\ge \sum_{j=0}^r\min\{\alpha_j,k-1\}-1.
$$
	Indeed, for $i=0$, only a vanishing order $a = 1$ can decrease the sum;
	the order $0$ contributes zero. For $1\le i\le k-3$, the
	only affected order below $k-1$ is $i+1$, whose contribution
	can decrease by at most one. For $i=k-2$, the orders $k-1$ and $k$ can both be
	corrected towards $k-2$, but rectification forces their
	resulting orders to be at least $k-2,k-1$ if both occur.
	Their combined contribution therefore decreases by at
	most one. Every other affected order remains at least
	$k-1$ and retains contribution $k-1$. Deleting negative
	orders after applying $\tailop_i$ induces no further loss.
	
	We now induct on $g$. In genus one, with a ramified double cover $[f \colon \widetilde{E} \rightarrow E, P, Q]$ we distinguish two cases, depending on the value $h^0(\widetilde{E}, L)$ for a line bundle $L$ satisfying $\Nm_f(L) = \omega_E(p+q)$. 
	\begin{enumerate}
		\item If $h^0(\widetilde{E}, L) = 1$, then the condition $h^0(\widetilde{E}, L(-P)) = h^0(\widetilde{E}, L)- 1$ implies that the vanishing sequence is simply $\Vec\alpha = (0)$. Furthermore, the Riemann-Roch Theorem implies that condition $h^0(\widetilde{E}, L) = 1$ is generic on $\Nm_f^{-1}(\omega_E(p+q))$. The required inequality in the hypothesis is trivially satisfied: 
		\[ \dim W^{\Vec\alpha}(f,h) = 1 \geq 1-0. \]
		\item If $h^0(\widetilde{E}, L) = 2$, then $L$ defines the unique $g^1_2$ on the hyperelliptic curve $\widetilde{E}$, and hence $L\cong \OO_{\widetilde{E}}(P+Q)$. Since $P$ is not a Weierstrass point, it follows that the vanishing orders at $P$ are $\Vec\alpha = (0,1)$. The required inequality in the hypothesis becomes 
		\[ \dim W^{\Vec\alpha}(f,h) = \dim \{\OO_{\widetilde{E}}(P+Q) \} = 0 \geq 1-1. \]
		\item For any other vanishing orders, the locus is empty and the expected dimension is negative.
	\end{enumerate} 
	In particular, the corollary is true in genus $1$. By the induction hypothesis, we assume it is true for genus up to $g-1$ and prove it for genus $g$. We already proved that 
	\[
	g-1-\sum_{a\in\tailop_i\Vec\alpha}\min\{a,k-1\}
	\le g-\sum_{j=0}^r\min\{\alpha_j,k-1\}.
	\]
	Using Proposition \ref{prop:ramified-dimension-recursion} and the induction hypothesis, we obtain
	$$
	\dim W^{\Vec\alpha}(f,P)
	\le g-\sum_{j=0}^r\min\{\alpha_j,k-1\}.
	$$
	
	Finally, we apply this bound for $\alpha = A_{2k-2}(\Vec e)$. Its entries smaller or equal to $2k-3$ are exactly
	\[
	0,1,\ldots,s_{\Vec e}(0)-s_{\Vec e}(1)-1,
	\]
	and we obtain the contribution
	$$\sum_{\alpha_j< 2k-3}\min\{\alpha_j,k-1\} = 0 + 1 + \cdots + s_{\Vec e}(0)-s_{\Vec e}(1)-1 = \binom{s_{\Vec e}(0)-s_{\Vec e}(1)}{2}.$$
	There are $s_{\Vec e}(1)$ entries in the higher rows, all
	at least $2k-2$, and each contributes $k-1$ to the sum. Hence
	\[
	\sum_{a\in A_{2k-2}(\Vec e)}\min\{a,k-1\}
	=(k-1)s_{\Vec e}(1)
	+\binom{s_{\Vec e}(0)-s_{\Vec e}(1)}{2}.
	\]
	Finally, summing the identity
	\[
	\max\{e_i+e_j-1,0\}
	=\max\{e_i-1,0\}+\max\{e_j-1,0\}
	+\ind_{e_i>0}\ind_{e_j>0}
	\]
	over $i>j$ and using that $\#\{i : e_i > 0\} = s_{\Vec e}(0) - s_{\Vec e}(1)$ gives the equality 
	$$(k-1)s_{\Vec e}(1) + 
	\binom{s_{\Vec e}(0) - s_{\Vec e}(1)}{2}
	=\sum_{i>j}\max\{e_i+e_j-1,0\}.$$
	
	The inclusion, and dimension inequality preceding
	Setting \ref{setting:ramified-tail} conclude the proof.
\end{proof}

\begin{remark} \label{remark:last-dimension}
	With the genus convention of Setting \ref{setting:etale-boundary},
	the normalized base has genus $g-1$. Thus, when its tower
	satisfies the recursive hypothesis above,
	Theorem \ref{thm:etale-ramified-comparison} gives
	\[
	\dim U^{\Vec e}(f_\eta,h_\eta)
	\le g-1-\sum_{i>j}\max\{e_i+e_j-1,0\}.
	\]
	If $e_k\geq e_{k-1} \geq \cdots \geq e_1$ and $e_k-e_1\le1$, the sum is $c(\Vec e)$, so this is the
	conjectural upper bound. 
\end{remark}
In particular, this implies \cite[Conjecture 1.4]{Jensen2026GeneralCovers}

\textbf{Proof of Theorem \ref{thm:intro-etale}.} The Theorem is already established by Jensen in \cite{Jensen2026GeneralCovers} in the range $k\geq r+1$, so we may assume the converse inequality holds. It is an immediate consequence of Remark \ref{remark:last-dimension} that for any vector $\Vec{e} = (e_1, \ldots, e_k)$ satisfying $\sum_{i=1}^k e_i \geq r+1$, we have 
	\[ \sum_{i>j}\max\{e_i+e_j-1,0\} \geq \sum_{i>j}(e_i+e_j-1) = (k-1)(r+1)- \binom{k}{2}.\]
In particular, this implies 
\[ \dim V^r(C,f) \leq g-1-(k-1)(r+1)+\binom{k}{2}. \]
Finally, for the balanced vector $\Vec{e}$ satisfying $e_k\geq e_{k-1} \geq \cdots \geq e_1$, $e_k-e_1\le1$ and  $\sum_{i=1}^k e_i = r+1$, the locus $U^{\Vec e}(f,h)$ is non-empty, see Proposition \ref{prop:balanced-prym-nonemptiness}. This concludes the proof.  \hfill $\square$

\begin{proposition}\label{prop:balanced-prym-nonemptiness}
	Let $k\geq 3$, $r\geq 0$ and let $\Vec a$ be the balanced splitting
	type with $|\Vec a|=r+1$. For a general tower
	$\widetilde C\xrightarrow{f}C\xrightarrow{h}\PP^1$,
	where $f$ is a connected \'etale double cover and $h$ has degree $k$,
	we have
	\[
	U^{\Vec a}(f,h)\neq\varnothing
	\qquad\text{whenever}\qquad g-1\geq c(\Vec a).
	\]
\end{proposition}

\begin{proof}
	Consider a general degree $k$ morphism
	$u\colon X=\PP^1\to\PP^1$. Choose $g$ general pairs $(x_i,y_i)$ of
	distinct points satisfying $u(x_i)=u(y_i)$. Identifying $x_i\sim y_i$
	gives a $k$-gonal curve $C_0$ of arithmetic genus $g$. Consider the
	connected \'etale double cover $f_0\colon\widetilde C_0\to C_0$
	obtained from two copies $X^+,X^-$ of $X$ by identifying
	\[
	x_i^+\sim y_i^-,\qquad y_i^+\sim x_i^-.
	\]
	
	Set $D=\sum_{i=1}^g(x_i+y_i)$ and $M=\OO_X(r)$. We consider line bundles
	$L$ of norm $\omega_{C_0}$ with restrictions
	\[
	L|_{X^+}=M,\qquad L|_{X^-}=\omega_X(D)\otimes M^{-1}.
	\]
	
	After trivializing $M$ at the marked points, the line bundle $L$
	is determined by gluing parameters
	$[\lambda_1\colon\cdots\colon\lambda_g]\in\PP^{g-1}$ with
	$\lambda_i\neq 0$ for every $i$. Indeed, for a fixed choice of these
	parameters, two sections $v\in H^0(X,\omega_X(D)\otimes M^{-1})$ and $ w\in H^0(X,M)$ glue to a global
	section of $L$ if and only if
	\[
	\operatorname{Res}_{y_i}v=\lambda_i w(x_i),\qquad
	\operatorname{Res}_{x_i}v=-\lambda_i w(y_i)
	\qquad\text{for every }1\leq i\leq g.
	\]
The opposite signs are imposed by the norm condition
$\Nm_{f_0}L\cong\omega_{C_0}$, which requires that differential $vw$ satisfies the residue conditions
\[
\operatorname{Res}_{x_i}(vw)+\operatorname{Res}_{y_i}(vw)=0
\qquad\text{for every }1\leq i\leq g.
\]
    Next, we consider the restriction map
	\[
	H^0(\widetilde C_0,L)\longrightarrow H^0(X^+,M)
	\]
	and we will prove it is injective. Indeed, take an element in the kernel whose restrictions to the two components are 	$v\in H^0(X,\omega_X(D)\otimes M^{-1})$ and $0 = w\in H^0(X,M)$. The residue conditions above imply $\operatorname{Res}_{x_i}v = \operatorname{Res}_{y_i}v = 0$, and hence $v$ is a section of $ H^0(X,\omega_X(D)\otimes M^{-1})$ without poles at $x_i$ and $y_i$. But this implies $v = 0$, since $h^0(X,\omega_X \otimes M^{-1}) = 0$. 
    
   Next, we describe the image of this restriction map. We claim
   that a section $w\in H^0(X,M)$ extends to a global section of
   $L$ if and only if
   \[
   \sum_{i=1}^g\lambda_i
   \bigl(w(x_i)\operatorname{ev}_{y_i}
   -w(y_i)\operatorname{ev}_{x_i}\bigr)=0
   \quad\text{in}\quad H^0(X,M)^\vee.
   \]
    To see this, we consider the residue exact sequence
    \[
    0\longrightarrow\omega_X\otimes M^{-1}
    \longrightarrow\omega_X(D)\otimes M^{-1}
    \xrightarrow{\operatorname{Res}} M^{-1}|_D
    \longrightarrow0, 
    \]
    and take its cohomology 
    \[
    0\longrightarrow H^0(X,\omega_X(D)\otimes M^{-1})\xrightarrow{\operatorname{Res}}\bigoplus_{i=1}^g(M_{x_i}^{-1}\oplus M_{y_i}^{-1})\xrightarrow{\delta}H^1(X,\omega_X\otimes M^{-1}).
    \]
    By exactness, a collection of prescribed residues is realized by $v\in H^0(X,\omega_X(D)\otimes M^{-1})$  if and only if the residues prescribed by the
    gluing conditions belong to $\ker\delta$. By Serre duality, the connecting homomorphism
    \[
    \delta\colon H^0(D,M^{-1}|_D)
    \longrightarrow H^1(X,\omega_X\otimes M^{-1})
    \cong H^0(X,M)^\vee
    \]
    is the dual of the evaluation map 
    \[
    H^0(X,M)\longrightarrow\bigoplus_{i=1}^g(M_{x_i}\oplus M_{y_i}).
    \]
    Explicitly, $\delta$ sends a collection of prescribed residues $(a_i,b_i)_{i=1}^g\in
    \bigoplus_{i=1}^g(M_{x_i}^{-1}\oplus M_{y_i}^{-1})$ to the linear function
    \[
    t\longmapsto\sum_{i=1}^g
    \bigl(a_it(x_i)+b_it(y_i)\bigr),
    \]
    and the residues are realized by some section $v\in H^0(X,\omega_X(D)\otimes M^{-1})$ if and only if the above linear function is $0$. But the section $w$ already determines the residues $a_i, b_i$ for $1\leq i \leq g$. Explicitly, the existence of the section $v$ is equivalent to 
    \[
    \sum_{i=1}^g\lambda_i
    \bigl(w(x_i)t(y_i)-w(y_i)t(x_i)\bigr)=0
    \qquad\text{for every }t\in H^0(X,M).
    \]
    
    Since we want to consider the locus of line bundle $L$ satisfying $	h^0(\widetilde C_0,L) \geq r +1$ and the morphism $H^0(\widetilde C_0,L) \rightarrow H^0(X^+, M)$ is injective, it follows that it must be an isomorphism of vector spaces. But the condition above implies that every section of $M$ extends if and only if
$$
		\sum_{i=1}^g\lambda_i
		\operatorname{ev}_{x_i}\wedge\operatorname{ev}_{y_i}=0
		\quad\text{in}\quad
		\bigwedge^2 H^0(X,M)^\vee.
$$
	We claim that the evaluation bivectors
	$\operatorname{ev}_{x_i}\wedge\operatorname{ev}_{y_i}$,
	for $1\leq i\leq g$, span a space of dimension $c(\Vec a)$.
	For this purpose, we define
	\[
	\Gamma_u=\{(x,y)\in X\times X\mid x\neq y,\ u(x)=u(y)\},
	\]
    and we compute the dimension of the vector space
	\[
	W_u\coloneqq\left\langle
	\operatorname{ev}_x\wedge\operatorname{ev}_y
	\ \middle|\ (x,y)\in\Gamma_u
	\right\rangle
	\subseteq\bigwedge^2 H^0(X,M)^\vee.
	\]
	
	Under the natural identification of $\bigwedge^2 H^0(X,M)$
	with the space of alternating bihomogeneous polynomials of
	bidegree $(r,r)$ on $X\times X$, the annihilator $W_u^\perp$ consists of
	those polynomials vanishing along $\Gamma_u$ and along the diagonal $\Delta \subseteq X \times X$. 
	
	Writing $u=[F_0:F_1]$, the space $\Gamma_u$ is the reduced divisor
	of bidegree $(k,k)$ defined (along with $\Delta$) by
	\[
	F_0(x)F_1(y)-F_1(x)F_0(y)=0.
	\]
	Consequently, every element of $W_u^\perp$ is divisible by
	$F_0(x)F_1(y)-F_1(x)F_0(y)$. Since both the elements of $W_u^\perp$ and $F_0(x)F_1(y)-F_1(x)F_0(y)$ are alternating, their quotient is symmetric of bidegree
	$(r-k,r-k)$. Conversely, every such symmetric polynomial gives
	an element of $W_u^\perp$ by multiplication with the defining
	equation $F_0(x)F_1(y)-F_1(x)F_0(y)$. Hence
	\[
	W_u^\perp\cong
	\operatorname{Sym}^2 H^0(X,\OO_X(r-k)),
	\]
	and we obtain
	\[
	\dim W_u
	=\binom{r+1}{2}
	-\binom{\max\{r+1-k,0\}+1}{2}
	=c(\Vec a).
	\]
	
	We now return to the $g$ pairs $(x_i,y_i)$ chosen at the
	beginning of the proof. Since $u$ has monodromy $S_k$,
	which acts transitively on ordered pairs of distinct sheets,
	the subspace $\Gamma_u$ is irreducible. By the definition
	of $W_u$, there exist $c(\Vec a)$ pairs in $\Gamma_u$ whose
	evaluation bivectors form a basis of $W_u$. As linear independence
	is an open condition, the same holds for $c(\Vec a)$ general
	pairs in $\Gamma_u$. In particular, any $c(\Vec a)$ of our $g$
	chosen evaluation bivectors form a basis of $W_u$.
			
	Consider the surjective linear map
	\[
	\Phi\colon\CC^g\longrightarrow W_u,\qquad
	(\lambda_1,\ldots,\lambda_g)\longmapsto
	\sum_{i=1}^g\lambda_i
	\operatorname{ev}_{x_i}\wedge\operatorname{ev}_{y_i}.
	\]
	Since $g-1\geq c(\Vec a)$, removing any one of the $g$
	evaluation bivectors leaves a spanning set of $W_u$.
	Consequently, $\ker\Phi$ is contained in no coordinate
	hyperplane. The locus of gluing parameters for which every
	section of $M$ extends is therefore a nonempty open subset of
	$\PP(\ker\Phi)$ of dimension $g-1-c(\Vec a)$.
	
	We next show that every line bundle $L$ obtained in this way
	has splitting type $\Vec a$. Denote by
	$h_0\colon C_0\to\PP^1$ the morphism induced by $u$ and set
	$A_0=(h_0\circ f_0)^*\OO_{\PP^1}(1)$. For every $n\geq0$,
	restriction to $X^+$ remains injective on sections, giving
	\[
	h^0(\widetilde C_0,L\otimes A_0^{-n})
	\leq h^0(X,M\otimes u^*\OO_{\PP^1}(-n))
	=\max\{r+1-kn,0\}.
	\]
Since $C_0$ is a Gorenstein curve, the norm condition endows
$((h_0\circ f_0)_*L)(1)$ with an orthogonal structure via finite
duality, cf. \cite[Chapter III, Exercises 6.10 and 7.2(a)]{Hartshorne}.
 Denoting its splitting type by $\Vec b$,
	we have $|\Vec b|=h^0(\widetilde C_0,L)=r+1$ and furthermore
	\[
	h^0(\widetilde C_0,L\otimes A_0^{-n})
	=\sum_{i=1}^k\max\{b_i-n,0\}
	\geq\max\{r+1-kn,0\}.
	\]
	Equality holds for every $n\geq0$, which characterizes the
	balanced splitting type $\Vec a$.
	
	Finally, consider a versal deformation of the tower over a base $B$.
	The relative canonical norm fiber is smooth of relative dimension
	$g-1$, since the relative Picard scheme is smooth and
	$\Nm_f\circ f^*=[2]$. In a neighborhood of $[L]$ in the relative canonical norm fiber,
	consider the locus of line bundles $L'$ on the fibers
	$\widetilde C_b$, $b\in B$, of splitting type $\Vec a$ with
	respect to $(f_b,h_b)$. By the deformation argument of
	Proposition \ref{prop:lowerbound}, every irreducible component
	of this locus containing $[L]$ has dimension at least 
	$$\dim B+g-1-c(\Vec a).$$
	As its special fiber has dimension $g-1-c(\Vec a)$, the fiber
	dimension inequality implies that the locus dominates $B$. In particular, smoothing to a general cover $\widetilde C\xrightarrow{f}C\xrightarrow{h}\PP^1$, we obtain $U^{\Vec{a}}(f,h) \neq \emptyset$, which is what we wanted to prove.
\end{proof}
\bibliographystyle{alpha}
\bibliography{main}

\bigskip
\noindent\begin{minipage}{\linewidth}
\scriptsize
\setlength{\parindent}{1.3em}
\hypersetup{urlcolor=black}
\textsc{Bud, Institut Mathématique de Toulouse; Université de Toulouse;
CNRS, \mbox{118 route de Narbonne}, \mbox{31062 Toulouse, France}}\par
\textit{Email address:} \href{mailto:andreibud95@protonmail.com}{\texttt{andreibud95@protonmail.com}}
\end{minipage}
\end{document}